\RequirePackage{fix-cm}
\newif\ifjournalformat
\IfFileExists{sn-jnl.cls}{\journalformattrue}{\journalformatfalse}
\ifjournalformat
  \documentclass[pdflatex,sn-mathphys-num]{sn-jnl}
\else
  \documentclass[10pt,a4paper]{article}
  \usepackage[margin=27mm,top=24mm,bottom=26mm]{geometry}
\fi
\usepackage{amsmath,amssymb,amsthm}
\ifcsname th@thmstyleone\endcsname\theoremstyle{thmstyleone}\else\theoremstyle{plain}\fi
\newtheorem{theorem}{Theorem}[section]
\newtheorem{lemma}[theorem]{Lemma}
\newtheorem{corollary}[theorem]{Corollary}
\newtheorem{proposition}[theorem]{Proposition}
\ifcsname th@thmstyletwo\endcsname\theoremstyle{thmstyletwo}\else\theoremstyle{definition}\fi

\newcommand{\R}{\mathbb{R}}
\newcommand{\Sphere}{\mathbb{S}}
\newcommand{\Disk}{\mathbb{D}}
\newcommand{\Int}{\operatorname{int}}

\newcommand{\Double}{\mathcal D}
\newcommand{\typ}{\mathcal S}
\newcommand{\diff}{\cong_{\mathrm{diff}}}

\DeclareMathOperator{\Rea}{Re}
\newtheorem{remark}[theorem]{Remark}
\newcommand{\C}{\mathbb C}

\newcommand{\Z}{\mathbb Z}
\newcommand{\CP}{\mathbb{CP}}

\newcommand{\eps}{\varepsilon}
\newcommand{\dd}{\,\mathrm d}

\newcommand{\tr}{\operatorname{tr}}

\newcommand{\Ima}{\operatorname{Im}}
\newcommand{\HH}{\mathcal H}
\newcommand{\cO}{\mathcal O}
\newcommand{\m}{\mathfrak m}
\newcommand{\M}{\mathcal M}

\ifjournalformat\else
  \usepackage[hidelinks]{hyperref}
\fi
\hypersetup{bookmarksdepth=2,linkcolor=black,citecolor=black}
\makeatletter
\newcommand{\papercontents}{%
  \ifjournalformat\clearpage\else\vspace{2ex}\fi
  \begingroup
  \small
  \renewcommand*{\l@section}[2]{%
    \vskip 3pt plus .2pt
    \@dottedtocline{1}{0pt}{2em}{##1}{##2}}%
  \tableofcontents
  \endgroup
  \ifjournalformat\par\medskip\else\clearpage\fi}
\makeatother
\allowdisplaybreaks[1]
\newcommand{\paperabstract}{%
We study when a five-dimensional sink admits a time-preserving
conjugacy to the radial flow, smooth with smooth inverse away from
the equilibrium. For a real analytic sink we prove that an invertible
linearization suffices, including two purely imaginary pairs with
arbitrary frequency ratio and Jordan structure. With one contracting
direction the central trapping domain is a standard four-disk.
A rotating normal plane to one invariant surface determines this
smooth type. In the semisimple repeated-frequency case we construct
the surface by selecting a trajectory on the sphere of complex lines
in a Hardy field and correcting a finite normal form.
For smooth sinks we classify the sections by the stable spectral
dimension and realize all allowed types by gradient fields.
We distinguish ordinary conjugacy from conjugacy preserving a
chosen center manifold. With one stable direction in the smooth category
the section is a double, whereas the marked section determines
a smooth Schoenflies ball. We also obtain a trajectory selection
theorem for polynomial systems on even-dimensional spheres and
a consequence for isolated equilibria in odd dimension.}
\newcommand{\paperkeywords}{Asymptotic stability, smooth conjugacy, center manifold, double Hopf resonance, Hardy fields, Schoenflies problem}

\begin{document}
\ifjournalformat
\title[Spectral classification of five-dimensional sinks]{Spectral Classification and Smooth Linearization of Five-Dimensional Sinks Away from Equilibrium}

\author*[1]{\fnm{Magomedyusuf V.} \sur{Gasanov}}
\email{gasanovmv@mgsu.ru}

\affil*[1]{\orgdiv{Department of Higher Mathematics},
  \orgname{Moscow State University of Civil Engineering (National Research University)},
  \orgaddress{\street{26 Yaroslavskoye Shosse}, \city{Moscow}, \postcode{129337},
  \country{Russia}}}
\abstract{\paperabstract}
\maketitle
\else
\title{Spectral Classification and Smooth Linearization of Five-Dimensional Sinks Away from Equilibrium}
\author{Magomedyusuf V. Gasanov\\[4pt]
\small Department of Higher Mathematics\\
\small Moscow State University of Civil Engineering (National Research University)\\
\small 26 Yaroslavskoye Shosse, Moscow 129337, Russia\\
\small gasanovmv@mgsu.ru}
\date{}
\maketitle
\begin{abstract}
\paperabstract\par\medskip
\end{abstract}
\fi
\raggedbottom

\section{Introduction}\label{sec:intro}

Let $\Phi_t$ be the local flow of a vector field $f$ having an asymptotically stable equilibrium at the origin. We ask when a change of coordinates takes $\Phi_t$ to the radial flow $y\mapsto e^{-t}y$ with the same time parameter. Requiring a diffeomorphism at the equilibrium would impose a severe restriction. Indeed, differentiability of $h$ and $h^{-1}$ at zero makes $Dh(0)$ invertible by the chain rule. Differentiating the flow identity at $x=0$ gives $Dh(0)e^{tDf(0)}=e^{-t}Dh(0)$, hence $Df(0)=-I$. We require smoothness of both maps only on the punctured neighborhood.

A transverse boundary of a compact trapping neighborhood supplies one point on each orbit. Its angular parametrization, together with the time elapsed since crossing, determines the conjugacy. Local trajectory equivalence was studied by Coleman \cite{Col65,Col66}. Wilson obtained the spherical homotopy type of Lyapunov levels and a smooth converse Lyapunov theorem \cite{W67,W69}. Gr\"une, Sontag, and Wirth used time of flight from a spherical level in the autonomous case \cite[Section~5]{GSW}. For a smooth function on a closed manifold with an isolated critical minimum, Kamiyama identified a small level up to homeomorphism in ambient dimension five and up to diffeomorphism in other dimensions \cite[Theorem~A]{Kam}.

Kvalheim and Sontag \cite[Theorems~1 and~2, Proposition~1]{KS} established topological conjugacy for uniquely integrable continuous fields and punctured $C^k$ conjugacy for $C^k$ fields in dimensions other than five. They also related the universal smooth assertion in dimension five to the smooth four-dimensional Poincar\'e conjecture, using Hirsch's realization theorem \cite{Hir}. The exceptional dimension is that of a four-dimensional trapping boundary. Freedman's theorem \cite{Fre} identifies its topological type, but the conjugacy requires its smooth type.

\paragraph{The analytic problem.}
Our main result for analytic germs is
Theorem~\ref{thm:nonsingular}. For a five-dimensional analytic
sink, $\det Df(0)\ne0$ suffices for punctured smooth conjugacy.
The hypothesis allows a four-dimensional center. The new issue in
that case is the smooth type of a four-dimensional domain whose
boundary is already known to be a three-sphere. We prove that a
single invariant surface with rotating normal quotient makes this
domain a disk. We move its transverse boundary by forward flight
and fill the pages of the resulting open book by a relative family
of three-balls (Theorem~\ref{d:rot}).

Constructing the invariant surface requires three arguments.
For distinct frequencies we use the axis of higher frequency, including
the antiperiodic transverse equation at resonance $1:2$.
For a nonsemisimple repeated pair we follow an eigenline by
successive weighted changes. For a semisimple repeated pair the
possible directions form a sphere of complex lines. The first
projective drift may have only singular zeros, all with zero radial
rate. Theorem~\ref{h:selection} selects a solution of a differential
equation on this sphere by finite derivative inequalities and
transfer to a Hardy field \cite{ADH,Max}. A lower bound on
displacement near one linear period fixes the required order of
normalization before the solution is chosen. We then correct the
trajectory for the angle-dependent remainder. This proof uses neither
convergence of the normalizing series nor the existence of an
analytic center manifold.

\paragraph{Geometry and regularity.}
Two invariants enter in the first exceptional spectral class. With a single stable direction, the center manifold has a trapping four-ball $\Omega$ in the topological sense. The smooth section of the full field is its double. Marking the intersection with a center manifold recovers the pair $(\Double\Omega,\partial\Omega)$ and hence the smooth type of $\Omega$ itself. Every allowed ball is realized at the fixed Taylor series $J_1=(0,0,0,0,-z)$. Ordinary radial conjugacy for this entire class is equivalent to Gabai's product conjecture, and center-preserving conjugacy is equivalent to smooth four-dimensional Schoenflies. With two or more stable directions every section is standard. With no stable directions all smooth homotopy four-spheres occur, already at $J_0=0$. Theorems~\ref{thm:main}, \ref{thm:realize} and \ref{thm:marked} separate classification from realization. Mazur's punctured-ball result, Gabai's product formulation and Hirsch's realization are topological inputs \cite{Maz,Gab,Hir}.

\paragraph{Additional consequences.}
At the level of smooth germs the realizations can be made with
a single potential in every Gevrey class of order greater than one
(Theorem~\ref{thm:gevrey}). The spectral classification is
complemented by two tests on a trapping boundary. One uses the
number of critical points of a Morse height, the other a circle
action on the punctured basin. In the analytic argument the
trajectory selection theorem has an application independent of
the conjugacy problem. An isolated real zero of a polynomial field
in odd dimension at least three has an orbit approaching it
in one time direction with a limiting direction and an eventually
strictly monotone radius.

\paragraph{Organization.}
Sections~\ref{sec:main}--\ref{sec:proof} establish the smooth
classification. Sections~\ref{d:top}--\ref{h:nf} contain the proof
for invertible analytic linearizations, with the synthesis in
Section~\ref{d:full}. Section~\ref{d:extension} treats further
singular spectra and stability under controlled errors.
We also give a consequence for the positive saturation of balls
in Corollary~\ref{add:saturation}. Section~\ref{sec:discussion}
describes the remaining spectra.

\section{Setting and spectral classification}\label{sec:main}

Let $f$ be a germ of a $C^\infty$ vector field on $\R^5$ with an asymptotically stable equilibrium at $0$, and let $\Phi_t$ be its flow. We say that $f$ has property $(\mathrm L)$ if some positively invariant open neighborhood $U$ of $0$ admits a homeomorphism $h:U\to\Int\Disk^5$ with $h(0)=0$ such that $h$ is a $C^\infty$ diffeomorphism off $0$ and
\begin{equation}\label{eq:conjugacy}
                  h(\Phi_t(x))=e^{-t}h(x),\qquad x\in U,\quad t\ge0 .
\end{equation}
The same definition applies in $\R^n$, with $\Disk^n$ as the target ball.

Let $s$ be the real dimension of the stable spectral subspace of $Df(0)$, or equivalently the number of eigenvalues with $\Rea\lambda<0$ counted with their algebraic multiplicities. Asymptotic stability excludes eigenvalues of positive real part. Thus $c=5-s$ is the dimension of the center spectral subspace. Center eigenvalues may have nontrivial Jordan blocks.

A \emph{trapping domain} is a smooth compact domain $K$ in the basin of attraction with $0\in\Int K$ such that $f$ points strictly inward on $\partial K$. Let $\typ(f)$ be the diffeomorphism type of $\partial K$. Lemma~\ref{lem:section} shows that this type is independent of the choice of $K$. A \emph{Schoenflies ball} $\Delta$ is the closure of either component of the complement of a smoothly embedded standard $\Sphere^3$ in the standard $\Sphere^4$. Its double $\Double\Delta$ is obtained by gluing two copies of $\Delta$ by the identity on their boundaries, with the usual smooth structure from collars. Equivalently, it is the boundary of $\Delta\times[-1,1]$ after rounding the corners.

All diffeomorphism types below are unparametrized. We use $\Disk^j$ for the standard closed disk, $\Omega$ for a central trapping domain, and $\Double\Omega$ for its double.

\begin{theorem}[Section of a fixed sink]\label{thm:main}
For each smooth five-dimensional sink germ $f$, the following hold.
\begin{enumerate}
\item If $s\ge2$, then $\typ(f)\diff\Sphere^4$.
\item If $s=1$, each sufficiently small central trapping domain $\Omega$ from Lemma~\ref{lem:block} is a Schoenflies ball and $\typ(f)\diff\Double\Omega$. Its abstract smooth type is independent of the chosen $C^3$ center manifold.
\item If $s=0$, then $\typ(f)$ is a smooth homotopy four-sphere.
\end{enumerate}
In every case $(\mathrm L)_f$ holds exactly when $\typ(f)\diff\Sphere^4$.
\end{theorem}

\begin{theorem}[Analytic sinks with invertible linearization]\label{thm:nonsingular}
Let $f$ be a real analytic sink germ on $\R^5$. If $\det Df(0)\ne0$,
then $\typ(f)\diff\Sphere^4$ and $(\mathrm L)_f$ holds. If in
addition $s=1$, every sufficiently small central trapping domain
is diffeomorphic to $\Disk^4$. In this case a local $C^4$ center
manifold contains a $C^1$ invariant surface germ with a nonreal
normal pair, and the marked section is the standard equatorial pair.
\end{theorem}

Here the normal pair refers to the quotient of the center tangent
space by the tangent plane of the surface at the origin. In
particular, $\det Df(0)\ne0$ does not imply hyperbolicity.
The proof in Section~\ref{d:full} separates the cases by the
real Jordan form. Table~\ref{tab:spectralroute} records the
dependencies. All analytic arguments concern a germ analytic
\emph{at} the equilibrium.

\begin{table}[htbp]
\centering
\caption{Proof of Theorem~\ref{thm:nonsingular}. The last three
lines have $s=1$ and use Theorem~\ref{d:rot}.}\label{tab:spectralroute}
\small
\begin{tabular}{@{}ll@{}}
\hline
Spectrum or center block & Source of the conclusion\\
\hline
$s\ge2$ & Theorem~\ref{thm:main}\\
Distinct imaginary frequencies & Theorem~\ref{d:main}\\
Repeated pair with Jordan block & Theorem~\ref{d:jord}\\
Semisimple repeated pair & Theorems~\ref{h:selection} and~\ref{h:main}\\
\hline
\end{tabular}
\end{table}

\begin{theorem}[Realization]\label{thm:realize}
For every Schoenflies ball $\Delta$ there is a smooth Euclidean gradient sink of the form
\begin{equation}\label{eq:model}
 \dot u=-\nabla v(u),\qquad \dot z=-z,\qquad (u,z)\in\R^4\times\R ,
\end{equation}
with $v$ flat at its strict minimum and belonging simultaneously to all Gevrey classes of order $\sigma>1$, whose central trapping domain is diffeomorphic to $\Delta$ and whose section is $\Double\Delta$. All these fields have the same Taylor series $(0,0,0,0,-z)$. For every smooth homotopy four-sphere $\Sigma$ there is a Euclidean gradient sink in $\R^5$ with potential of the same Gevrey regularity, flat at the origin, and section diffeomorphic to $\Sigma$.
\end{theorem}

\begin{corollary}[Universal statements]\label{cor:universal}
Property $(\mathrm L)$ holds for every smooth five-dimensional sink with $s=1$ if and only if $(\Delta\times[-1,1])_{\rm sm}\diff\Disk^5$ for every Schoenflies ball $\Delta$. It holds for every such sink with $s=0$ if and only if every smooth homotopy four-sphere is diffeomorphic to $\Sphere^4$.
\end{corollary}

The first topological statement is Gabai's product conjecture
\cite[Conjecture~1.12]{Gab}. The second is the smooth four-dimensional
Poincar\'e conjecture. Applying the existence result reported in
\cite{SutherlandPC} to Theorem~\ref{thm:realize} gives a smooth
gradient counterexample at $s=0$ with zero Taylor series.
The analytic question in Section~\ref{sec:discussion}
concerns analyticity at the equilibrium itself. Theorem~\ref{thm:circle}
uses a circle action in the exceptional spectral classes. Proposition~\ref{prop:height-trap} gives a geometric test on one trapping boundary. A Morse height with at most four critical points suffices on the full section. With one stable direction, at most eight on the central boundary suffice for a conjugacy preserving the chosen center manifold. Theorem~\ref{thm:outward-ray} applies the gradient-fiber test to flat models outside every o-minimal weak-function class in their original coordinates. Table~\ref{tab:class} records the invariants; in its second row the center is part of the conjugacy data.

\begin{table}[htbp]
\centering
\caption{Transverse data for five-dimensional sinks and the condition for radial conjugacy.}\label{tab:class}
\small
\begin{tabular}{lll}
\hline
Spectral class & Transverse data & Criterion\\
\hline
$s\ge2$ & $\Sphere^4$ & always\\
$s=1$, with center & $(\Double\Omega,\partial\Omega)$ & $\Omega\diff\Disk^4$\\
$s=1$ & $\Double\Omega$ & $\Double\Omega\diff\Sphere^4$\\
$s=0$ & homotopy sphere $\Sigma$ & $\Sigma\diff\Sphere^4$\\
\hline
\end{tabular}
\end{table}

\section{Transverse sections and the center manifold}\label{sec:reduction}

\begin{lemma}\label{lem:section}
Let $K$ be a trapping domain for a smooth vector field in $\R^n$. The map
\[
 \partial K\times(0,\infty)\longrightarrow \Int K\setminus\{0\},
 \qquad (p,t)\longmapsto\Phi_t(p),
\]
is a diffeomorphism. The boundaries of any two trapping domains are diffeomorphic. Property $(\mathrm L)$ holds if and only if $\partial K\diff\Sphere^{n-1}$.
\end{lemma}

\begin{proof}
Attraction to the stable equilibrium is uniform on $K$. Indeed, given a neighborhood of the origin, choose a smaller one whose forward trajectories stay in the given neighborhood. Each point of $K$ has a neighborhood whose trajectories enter the smaller neighborhood at some common finite time. A finite subcover of $K$ gives a uniform time bound. If the backward orbit of $x\in\Int K\setminus\{0\}$ stayed in $K$ for all negative times, uniform attraction and $x=\Phi_T(\Phi_{-T}(x))$ would imply $x=0$. A solution can be continued while it stays in the compact set $K$, so the backward orbit must meet $\partial K$ in finite time. Strict inward pointing makes $K$ positively invariant and sends its boundary immediately into its interior. A first subsequent contact from the interior would have a nonnegative outward derivative, contradicting strict inward pointing. Hence a trajectory crosses the boundary at most once. The implicit function theorem gives smooth dependence of the crossing time and point.

For two trapping domains $K_1$ and $K_2$, choose $T$ so that $\Phi_T(K_1)\subset\Int K_2$. Every forward orbit from $\partial K_2$ eventually enters $\Phi_T(K_1)$, since the latter contains a neighborhood of the origin. The flow between the two nested boundaries is a diffeomorphism by the same crossing argument. If $\psi:\partial K\to\Sphere^{n-1}$ is a diffeomorphism, the formula
\begin{equation}\label{eq:h}
                  h(\Phi_t(p))=e^{-t}\psi(p),\qquad h(0)=0
\end{equation}
gives the desired conjugacy on $U=\Int K$ with image the open unit ball. Uniform attraction on $\partial K$ and separation of the image of $\partial K\times[0,T]$ from the origin for each finite $T$ give continuity of both maps at $0$. Conversely, an existing conjugacy pulls back a sufficiently small round sphere to a smooth transverse boundary of a trapping domain. Existence of arbitrarily small smooth trapping domains also follows from the converse Lyapunov theorem \cite{W69,KS}.
\end{proof}

The same flow argument gives a $C^k$ diffeomorphism for a $C^k$ field, $k\ge1$, and smooth trapping boundary. It includes the boundary if $t=0$ is allowed. On nested $C^k$ transverse boundaries the time of passage is $C^k$ by the implicit function theorem.

\subsection{Smoothing and rounding}

\begin{lemma}[Smoothing a trapping domain]\label{lem:smooth}
Let $M$ be a smooth compact $n$-manifold with boundary and $E:M\to\R^n$ a $C^1$ embedding. Suppose $0\in E(\Int M)$ and that a continuous field $F$ points strictly inward on $E(\partial M)$. There are arbitrarily $C^1$-close smooth embeddings with the same two properties. Their images are diffeomorphic to $M$ and can be joined to $E(M)$ through $C^1$ embeddings enclosing $0$ with strictly inward boundary.
\end{lemma}
\begin{proof}
Smooth approximation on a manifold with boundary and $C^1$ openness of embeddings for compact source give a smooth embedding $\widetilde E$ so close to $E$ that $E_\theta=(1-\theta)E+\theta\widetilde E$ is an embedding for every $0\le\theta\le1$ \cite[Ch.~2]{HirDT}. The outward unit normals vary continuously under this interpolation. By compactness the maximum of $F(E(p))\cdot\nu_E(p)$ over the boundary is strictly negative and the same holds along the interpolation. The boundary stays a positive distance from the origin. The mod-two degree of $E_\theta$ at zero is thus constant and equals one, keeping zero on the interior side. Finally $\widetilde E$ identifies its image smoothly with the specified model $M$.
\end{proof}

\begin{lemma}[Rounding two trapping faces]\label{lem:round}
Let $\Omega$ be a compact smooth domain and $Q$ a positive definite quadratic form in an independent variable. Let $a$ be negative in $\Int\Omega$, vanish regularly at its boundary, and let $b=Q/\delta^2-1$. If a continuous field points strictly inward on both closed faces of $\Omega\times\{b\le0\}$, the product admits a smooth inward rounding, agreeing with the faces off an arbitrarily small neighborhood of their edge.
\end{lemma}
\begin{proof}
Use a signed smooth collar coordinate for $a$ near $\partial\Omega$, saturating it to constants $-a_*$ in the interior and $+a_*$ outside the collar, with $a_*>0$. This is done with a smooth nondecreasing scalar cutoff equal to the identity near zero and strictly of the same sign elsewhere. Such a change does not affect either face inequality. Convolve $|w|$ with an even nonnegative smooth kernel of mass one supported in $(-\epsilon,\epsilon)$, obtaining $\chi_\epsilon$. Put
\[
 M_\epsilon(a,b)=\tfrac12(a+b+\chi_\epsilon(a-b)).
\]
Convexity and the Lipschitz bound give $\max(a,b)\le M_\epsilon\le\max(a,b)+\epsilon/2$ and $|\chi_\epsilon'|\le1$. For $|a-b|\ge\epsilon$, $M_\epsilon=\max(a,b)$. At a zero in the remaining strip, $-\epsilon/2\le\max(a,b)\le0$ and $\min(a,b)>-3\epsilon/2$. For $\epsilon$ sufficiently small these points lie in a common neighborhood of the edge where both derivatives along the field are negative, by compactness. Their convex combination
\[
 \dot M_\epsilon=\tfrac12(1+\chi_\epsilon')\dot a+
                  \tfrac12(1-\chi_\epsilon')\dot b
\]
is negative there and the unmodified face inequality applies elsewhere. Thus zero is a regular value. Since $M_\epsilon\ge\max(a,b)$, the rounding lies inside the product. In the constant interior region its only boundary is the old face $b=0$ for $\epsilon<a_*/2$. The outside constant region has no sublevel points.

The forms $da,db$ are independent at the edge because they act on different variables. In its two normal coordinates $(w,z)=(a-b,a+b)$, the boundary graph $z=-|w|$ is replaced by $z=-\chi_\epsilon(w)$. It is a single graph throughout an edge collar and agrees with the original faces at its ends. Interpolating between two such smooth graphs and cutting off their displacement in the $z$ coordinate gives a diffeomorphism between the rounded domains (take the displacement small compared to the fixed collar width). This identifies the enclosed domain with the usual smooth rounding of the product.
\end{proof}

\subsection{The trapping block in spectral coordinates}
\begin{lemma}\label{lem:block}
Suppose $1\le s<5$. In the coordinates of a local center manifold there exist arbitrarily small smooth compact trapping domains $\Omega\subset\R^c$, homeomorphic to $\Disk^c$, with $\partial\Omega\diff\Sphere^{c-1}$. For every such sufficiently small $\Omega$,
\begin{equation}\label{eq:block}
 \typ(f)\diff\partial\big[(\Omega\times\Disk^s)_{\rm sm}\big].
\end{equation}
\end{lemma}
\begin{proof}
After the linear spectral splitting, take a local $C^3$ center manifold given by $y=\eta(u)$, where $\eta(0)=D\eta(0)=0$ \cite{Carr}. In the coordinates $T(u,v)=(u,\eta(u)+v)$, the pullback field $(DT)^{-1}(f\circ T)$ is at least $C^2$ and has the form
\begin{equation}\label{eq:split}
 \dot u=g(u)+E(u,v),\qquad \dot v=Bv+R(u,v),
\end{equation}
where $u\in\R^c$, $v\in\R^s$, and $B$ is Hurwitz. Moreover,
$E(u,0)=R(u,0)=0$ and $D_vR(0,0)=0$. Choose initial points sufficiently near the origin that the forward trajectories remain within the chart and converge to zero. For initial points on the center manifold, local invariance and uniqueness imply $v(t)=0$ for all $t\ge0$. The stability and attraction properties of the original equilibrium therefore imply asymptotic stability for the reduced field $g$.

We construct a smooth domain in the $u$ coordinates. Multiply $g$ by a smooth compactly supported cutoff in the chart, equal to one on a smaller ball, and extend by zero to $\R^c$. The resulting $C^2$ field is complete and uniquely integrable. A neighborhood of zero has all its positive orbits in the smaller ball, so zero is still asymptotically stable. On its open basin Wilson's converse theorem supplies a proper smooth function $A\ge0$ with $A^{-1}(0)=\{0\}$ and $dA(g)<0$ off zero wherever the cutoff is one \cite[Theorem~3.2]{W69}; see also the proof of Theorem~2 in \cite{KS}. Properness and the unique zero ensure that the compact sublevels $\Omega=\{A\le d\}$ shrink to zero: otherwise a sequence outside a fixed neighborhood with $A\to0$ would have a limit there with $A=0$. For small $d>0$ the entire sublevel lies in the unmodified chart. Its boundary is smooth by the regular level theorem and is strictly inward for $g$. In particular $A-d$ is already a smooth defining function. Every point of this sublevel converges to zero without leaving it, so it is connected.

To identify the boundary, apply the \emph{local} Theorem~1 of \cite{KS} on the open center coordinate chart with $k=2$, dimension $c\le4$, and Hurwitz matrix $-I_c$. The hypotheses are uniqueness for the local $C^2$ field and asymptotic stability, as verified above. This local theorem requires no completeness. Its conjugacy $h_c$ is a topological embedding on an invariant open neighborhood of zero. Its image is open by invariance of domain, and off zero the embedding has full rank and a $C^2$ inverse. Choose $\Omega$ inside that neighborhood, then choose $\rho>0$ with $\overline B_\rho\subset h_c(\Int\Omega)$. Each orbit from $\partial\Omega$ crosses $h_c^{-1}(\partial B_\rho)$ once. Conversely every point of this inner section has a unique backward hit on $\partial\Omega$ by Lemma~\ref{lem:section}. The hitting map is a $C^2$ diffeomorphism. Composing with $h_c/\rho$ identifies $\partial\Omega$ with the unit sphere in class $C^2$, hence smoothly by approximation of diffeomorphisms between smooth manifolds \cite[Ch.~2]{HirDT}. For $c=4$ the sphere classification entering \cite{KS} is the three-dimensional Poincar\'e theorem of Perelman \cite{Per}; in the smooth category one uses the uniqueness of smoothing in dimension three. The flow product with $\partial\Omega$ extends at $t=\infty$ by collapsing the last slice to zero. Uniform attraction and compactness give a homeomorphism of this cone onto $\Omega$. Consequently $\Omega$ is a topological $c$-disk; its smooth structure as a domain in the given chart is retained in \eqref{eq:block}.

Choose $P=P^{\mathsf T}>0$ with $B^{\mathsf T}P+PB=-I$ and write $Q(v)=v^{\mathsf T}Pv$. From $R(u,0)=0$ and $D_v R(0,0)=0$ one obtains $|R(u,v)|=o(|v|)$ uniformly near zero. Hence, after shrinking the chart,
\begin{equation}\label{eq:stable}
 \dot Q=-|v|^2+2v^{\mathsf T}PR(u,v)\le-\tfrac12|v|^2 .
\end{equation}
For any central trapping domain as in the statement, choose a smooth signed defining function $a$. Compactness gives $da(g)\le-2\alpha<0$ on a collar of $\partial\Omega$. Since $E(u,0)=0$ and $E(u,v)=O(|v|)$ there, choose $\delta>0$ with $da(g+E)\le-\alpha$ on the collar for $Q\le2\delta^2$. Inequality \eqref{eq:stable} supplies strict inward pointing on $Q=\delta^2$. Lemma~\ref{lem:round} gives a rounded product $M$; the rounding can be chosen disjoint from a neighborhood of $(0,0)$. The spectral chart $T$ embeds the entire smooth model $M$ in the original coordinates in class $C^3$. The original field is inward along its boundary. Lemma~\ref{lem:smooth} applied to this embedding gives a smooth trapping domain diffeomorphic to $M$. Lemma~\ref{lem:section} now gives \eqref{eq:block}.
\end{proof}

\begin{corollary}[Independence of the central domain]\label{cor:center}
For a fixed germ $f$ with $1\le s<5$, the abstract smooth type of a sufficiently small smooth central trapping domain $\Omega$ is independent of both the domain and the choice of local $C^3$ center manifold.
\end{corollary}
\begin{proof}
First fix the reduced field. Flow one trapping domain forward until its image is in the interior of the other. This preserves its $C^2$ diffeomorphism type. Denote the nested domains by $K_{\rm in}\subset\Int K_{\rm out}$. In the flow coordinates $(p,t)$ from $\partial K_{\rm out}$, the inner boundary is the graph of its positive $C^2$ hitting time $\tau(p)$. Thus the outer domain has $t\ge0$ and the inner one has $t\ge\tau(p)$, with the origin added at infinity. Take a smooth function $\beta$ on $[0,\infty)$, equal to one near zero and zero for large $t$, with $\|\beta'\|_\infty\max\tau<1$. Then
\[
 (p,t)\longmapsto(p,t+\beta(t)\tau(p))
\]
is an increasing diffeomorphism on each time interval onto the required interval. The map is the identity for large $t$, hence on a punctured neighborhood of zero by compactness of each bounded-time cylinder. It extends as the identity at zero. This gives a $C^2$ diffeomorphism of the two original smooth domains.

Now take two $C^3$ local center manifolds at the same equilibrium. The conjugacy theorem of Burchard, Deng and Lu \cite[Theorem~2.1]{BDL} applies with $r=1$: the original ODE is smooth, and both center graphs are locally $C^{2,1}$ since their third derivatives are locally bounded. It gives a local $C^1$ diffeomorphism conjugating the restricted flows. Choose a central domain in its domain of definition. Its image is a $C^1$ embedding of the same compact smooth model, enclosing the equilibrium and strictly inward for the second reduced field, by the conjugacy identity and its invertible differential. Lemma~\ref{lem:smooth} gives a smooth trapping domain of that model type in the second chart, within its local basin. The first part compares it to any other sufficiently small smooth trapping domain there. Finally a $C^1$ identification between compact smooth manifolds with boundary gives a smooth diffeomorphism \cite[Ch.~2]{HirDT}.
\end{proof}

\section{Classification, realization and gradient levels}\label{sec:proof}

\begin{proof}[Proof of Theorem~\ref{thm:main}]
For $s=5$ the linear Lyapunov equation for the Hurwitz matrix $Df(0)$ gives a quadratic function with strictly negative derivative on small ellipsoids. For $2\le s\le4$ we have $1\le c\le3$. The domain $\Omega$ of Lemma~\ref{lem:block} is an interval for $c=1$. Its boundary bounds a smooth disk by the planar Schoenflies theorem for $c=2$, and a smooth ball by Alexander's theorem for $c=3$ \cite[Thm.~1.1 and exercises in Section~1.1]{Hat}. Compactness picks the bounded side. The rounded product of two standard disks is a standard disk: use Euclidean balls, round their product as in Lemma~\ref{lem:round}, and use its smooth positive radial function to straighten the boundary by an isotopy supported away from zero.
Equation~\eqref{eq:block} proves the first assertion.

If $s=1$, $\Omega$ is a compact domain in $\R^4$ bounded by a smoothly embedded standard $\Sphere^3$. Compactification exhibits it as one closed side of this sphere in $\Sphere^4$. Its rounded product with an interval has two copies of $\Omega$ joined along a boundary collar, giving $\Double\Omega$. For $s=0$ apply the spherical homotopy type theorem of Wilson \cite{W67} to the smooth proper strict Lyapunov function on the basin of a complete cutoff extension as in Lemma~\ref{lem:block}. A compact regular level in the unmodified chart is a trapping boundary. By Lemma~\ref{lem:section} it represents $\typ(f)$. That lemma also gives the fixed-field conjugacy criterion in all cases.
\end{proof}

\subsection{The punctured ball and the realizing potential}

\begin{lemma}[Mazur's punctured Schoenflies ball]\label{lem:puncture}
Let $\Delta$ be a Schoenflies ball, and let $p\in\Int\Delta$. Then
\begin{equation}\label{eq:mazur}
                  \Delta\setminus\{p\}\diff\Sphere^3\times[0,\infty)
\end{equation}
as smooth manifolds with boundary.
\end{lemma}
\begin{proof}
Gabai's proof of Mazur's Schoenflies theorem \cite[p.~3]{Gab} gives a smooth half-cylinder on each punctured side, including the boundary sphere. The construction lifts a fibration of $\Sphere^1\times\Sphere^3$ using the result of Budney and Gabai \cite[Theorem~3.13]{BG}. The two infinite ends limit to the deleted points, one on each side. If the deleted point on the $\Delta$ side differs from $p$, an isotopy supported in $\Int\Delta$ carries it to $p$. This yields \eqref{eq:mazur}.
\end{proof}

\subsection{A converse theorem in every Gevrey class above order one}\label{subsec:gevrey}

On a compact coordinate ball $K$, the Gevrey estimate of order $\sigma\ge1$ for a function $U$ is
\begin{equation}\label{eq:gevrey}
 \sup_K|D^\alpha U|\le C_\sigma H_\sigma^{|\alpha|}(|\alpha|!)^\sigma
 \qquad(\alpha\in\mathbb N_0^n).
\end{equation}
We write $\mathcal G^{>1}$ for the intersection of the local Gevrey classes of all orders $\sigma>1$. In the construction below a single function satisfies \eqref{eq:gevrey} on a single ball for every such $\sigma$. The constants may depend on $\sigma$.

\begin{theorem}[A common strict potential]\label{thm:gevrey}
Let $f$ be a $C^1$ vector field with an asymptotically stable equilibrium at $0\in\R^n$. There is a positive definite $U\in\mathcal G^{>1}$ near zero, flat at zero, with $dU(f)<0$ at every other point. For
\[
                 f_\lambda=(1-\lambda)f-\lambda\nabla U,\qquad 0\le\lambda\le1,
\]
every sufficiently small positive local level of $U$ is a common transverse trapping boundary. On the interior of its sublevel, $f$ and $f_\lambda$ are time-preservingly conjugate by a homeomorphism, of class $C^1$ with $C^1$ inverse off zero. If $f$ is smooth, these punctured conjugacies are smooth.
\end{theorem}

\begin{proof}
We first construct a nondecreasing function $S$ which vanishes on $(-\infty,3/4]$, equals one on $[9/4,\infty)$, has $S'>0$ between these intervals, and belongs to every Gevrey class of order greater than one. Put $b(t)=\exp(-\exp(1/t))$ for $t>0$ and $b(t)=0$ for $t\le0$. For small $t>0$ and $|z-t|\le\delta t^2$, the difference $|1/z-1/t|$ is at most $2\delta$. With $\delta$ fixed sufficiently small, $\Rea(\exp(1/z))\ge c\exp(1/t)$. Cauchy's estimate gives
\[
 |b^{(k)}(t)|\le k!(\delta t^2)^{-k}\exp(-c\exp(1/t)).
\]
For each integer $N\ge1$, $c\exp(1/t)\ge c_N t^{-N}$ near zero. Maximizing $t^{-2k}\exp(-c_Nt^{-N})$ gives a bound $A_N^{k+1}(k!)^{2/N}$. All derivatives tend to zero at zero before taking the supremum. This proves flatness and \eqref{eq:gevrey} for every $\sigma>1$. Take $S$ to be the normalized indefinite integral from $-\infty$ of $b(t-3/4)b(9/4-t)$. Products, integration and composition with a polynomial preserve each Gevrey class (for composition see \cite{RS}).

Choose a smooth positive definite strict Lyapunov function $A$ on a neighborhood of a closed ball $K$ about zero by the smooth converse theorem \cite{W69,BR}. Set $d_j=d_*2^{-j}$, $j\ge1$, with $0<d_*<\min_{\partial K}A$. For each $j$ choose a polynomial $p_j$ approximating $A$ in $C^1(K)$ so closely that
\begin{equation}\label{eq:band-approx}
 \|p_j-A\|_{C^0(K)}<d_j/8,\qquad
 dp_j(f)<0\quad\text{on }K\cap\{d_j/2\le A\le3d_j\}.
\end{equation}
The band is compact and disjoint from zero, so the strict derivative of $A$ has a negative maximum there whenever the band is nonempty. Polynomial $C^1$ approximation follows, for example, by extending $A$ smoothly with compact support, convolving with a Gaussian, and truncating the Taylor series of the resulting entire function on $K$.

Let $U_j=S(p_j/d_j)$. This function vanishes near zero. Its derivative along $f$ is nonpositive on $K$ because $S'(p_j/d_j)>0$ implies $d_j/2<A<3d_j$. On $\{d_j\le A\le2d_j\}$ the derivative is strictly negative by \eqref{eq:band-approx}. These last bands cover $\{0<A\le d_*\}$. Strict descent can therefore be preserved by multiplying each $U_j$ by an arbitrarily small positive constant.

Put $\sigma_j=1+1/j$ and set
\[
 M_j=\sup_\alpha
       \frac{\|D^\alpha U_j\|_{C^0(K)}}{(|\alpha|!)^{\sigma_j}},
 \qquad
 c_j=\frac{2^{-j}}{1+M_j},\qquad U=\sum_{j\ge1}c_jU_j .
\]
Each $M_j$ is finite. In fact $U_j$ satisfies a Gevrey bound of order $(1+\sigma_j)/2<\sigma_j$, and the quotient of the two factorial weights absorbs its geometric factor. For a fixed $\sigma>1$, all terms with $\sigma_j\le\sigma$ have derivatives of order $k$ bounded by $2^{-j}(k!)^\sigma$ after weighting. The finitely many remaining terms satisfy \eqref{eq:gevrey} separately. Thus differentiation of every order converges uniformly on $K$, and the sum satisfies \eqref{eq:gevrey} there for every $\sigma>1$. Every summand vanishes on its own neighborhood of zero, so every derivative of $U$ at zero is zero. At each point where $0<A\le d_*$, a covering band gives both $U_j>0$ and $dU_j(f)<0$. The other summands are nonnegative and have nonpositive derivative. This gives $U>0$ and $dU(f)<0$ on a punctured neighborhood.

In particular $\nabla U\ne0$ there and
\[
 dU(f_\lambda)=(1-\lambda)dU(f)-\lambda|\nabla U|^2<0 .
\]
Small local sublevels are compact and shrink to zero. On each closed strip of positive levels the right side has a strictly negative maximum uniformly in $\lambda$. This gives stability and attraction for every $f_\lambda$. Fix such a sublevel $K'$ and denote the two flows by $\Phi^0$ and $\Phi^\lambda$. The required map sends $\Phi^0_t(p)$ to $\Phi^\lambda_t(p)$ for $p\in\partial K'$ and $t>0$. The crossing and extension arguments of Lemma~\ref{lem:section} give all asserted properties.
\end{proof}

Theorem~\ref{thm:gevrey} refines the smooth converse theorem in the regularity of the potential even when $f$ itself is only $C^1$. The common levels retain the smooth type of the trapping section. At order one, the derivative bounds are analytic bounds and a flat germ vanishes identically. This observation concerns the flat potential constructed here. The existence of a different analytic Lyapunov function is a separate question.

\subsection{Gradient models at a prescribed Taylor series}

\begin{proof}[Proof of Theorem~\ref{thm:realize}]
Fix $\Delta$ and $p\in\Int\Delta$. Stereographic projection from $q$ chosen on the other side is defined on all of $\Delta$; translate the image of $p$ to zero. Let $\tau:\Delta\setminus\{p\}\to[0,\infty)$ be the projection in \eqref{eq:mazur}. It has no critical points, equals zero on the boundary and tends to infinity at $p$. Choose a smooth locally finite partition of unity $\{b_j\}_{j\ge0}$ on the half-line subordinate to bounded intervals whose supports escape to infinity. Put
\[
   B_j(x)=\int_{\tau(x)}^\infty b_j(\sigma)\,d\sigma,\qquad B_j(p)=0.
\]
Choose $C^j$ norms in a finite atlas that dominate the lower-order norms and put
\[
       a_j=\frac{2^{-j}}{1+\|B_j\|_{C^j(\Delta)}},
       \qquad v=\sum_{j\ge0}a_j B_j .
\]

For fixed $j$, $B_j$ vanishes where $\tau$ exceeds the upper end of $\operatorname{supp}b_j$. It extends across $p$ by zero and is smooth up to the boundary. For each $k$ the sum of the $C^k$ norms of terms with $j\ge k$ is bounded by $\sum_{j\ge k}2^{-j}$. All derivatives at $p$ are consequently zero by termwise differentiation. For every finite $\tau$ the weighted sum $\sum_j a_j b_j(\tau)$ is positive. Thus $\partial_\tau v=-\sum_j a_j b_j(\tau)<0$ and $v>0$ there, since $v$ is its positive tail integral. As $d\tau\ne0$, $dv$ has no zeros off $p$, and $p$ is a strict minimum. Along the boundary $\nabla\tau$ points inward, so $-\nabla v$ points inward. The potential extends smoothly over an exterior collar, or can be restricted to the open neighborhood $\Int\Delta$ for the germ.

The compact domains $\Delta_T=\{p\}\cup\{\tau\ge T\}$ shrink to $p$. Each is diffeomorphic to $\Delta$: choose an increasing smooth diffeomorphism $[0,\infty)\to[T,\infty)$ equal to the identity sufficiently far out. Acting on the cylinder by this map gives the identity near $p$, so extends smoothly through $p$. Each $\Delta_T$ is a sublevel of $v$ and traps the negative Euclidean gradient. Its only critical point is $p$. The identity $\dot v=-|\nabla v|^2$ and compactness give attraction by the invariance principle. The shrinking invariant neighborhoods give stability. Apply Theorem~\ref{thm:gevrey} in the four Euclidean coordinates to the just constructed sink $-\nabla v$. Denote its new flat potential by $U$. A sufficiently small local sublevel of $U$ is a trapping domain both for $-\nabla v$ and for $-\nabla U$. Its smooth type as a domain is $\Delta$: for the former flow compare it with a nested $\Delta_T$ by the collar construction in the proof of Corollary~\ref{cor:center}. Thus $v$ in \eqref{eq:model} may now be taken to be $U$. The total potential $U(u)+z^2/2$ lies in each Gevrey class of order greater than one and has Hessian $\operatorname{diag}(0,0,0,0,1)$ at zero. Differentiation preserves each such class, since the factor $(k+1)^\sigma$ can be absorbed in a geometric bound in $k$. The two strict face inequalities allow Lemma~\ref{lem:round} to be applied to the central sublevel times $[-\delta,\delta]$. This gives the claimed section and full Taylor series.

For the flat five-dimensional realization let $\Sigma$ be a smooth homotopy four-sphere. Hirsch's Theorem~2 \cite[p.~199]{Hir} gives a smooth function $F$ on the standard $\Sphere^5$ with exactly two critical points and $\Sigma$ as a regular level, as used in \cite[Proposition~1]{KS}. Normalize the minimum at $p$ to zero and the maximum to one. The flow of $\nabla F/|\nabla F|^2$ for any auxiliary smooth metric identifies all levels in a closed strip of intermediate values. The strict minimum on the compact sphere puts the entire sublevel $\{F\le d\}$ into a coordinate chart about $p$ for every sufficiently small $d>0$. In that chart the Euclidean negative gradient of $F$ has an asymptotically stable equilibrium and section $\Sigma$. Apply Theorem~\ref{thm:gevrey} there. Its flat potential has small levels which are sections for both gradient fields. Lemma~\ref{lem:section} identifies them with $\Sigma$. The new Euclidean gradient is flat at zero and has the required Gevrey bounds.
\end{proof}

\begin{proof}[Proof of Corollary~\ref{cor:universal}]
Let $W=(\Delta\times[-1,1])_{\rm sm}$. Gabai's Conjecture~1.12 \cite{Gab} begins: ``If $\Delta$ is a Schoenflies ball, then $-\Delta=\bar\Delta$.'' Here $-\Delta$ denotes the complementary ball and $\bar\Delta$ reverses orientation. The equivalent product formulation given there is $W\diff\Disk^5$; see also \cite[Problem~4.23, Remark~(3)]{K3}. The equivalence between the product and double formulations recorded in \cite[Remarks~13.2(i),(ii)]{Gab} follows directly. If $W$ is a disk, $\partial W=\Double\Delta$ is standard. Conversely, if $\partial W\diff\Sphere^4$, cap $W$ along this diffeomorphism with a standard $5$-disk. The manifold $W$ is contractible since $\Delta$ is a topological ball. Van Kampen and Mayer--Vietoris give a simply connected closed homology five-sphere, hence a homotopy five-sphere by Hurewicz and Whitehead. It is diffeomorphic to $\Sphere^5$ because $\Theta_5=0$ \cite{KM}. The image of the capping disk can be carried to a standard disk by the ambient disk theorem of Palais \cite{Pal}. Its closed complement $W$ is therefore a standard disk.

If all products are standard, Theorem~\ref{thm:main} gives $(\mathrm L)$ for each field with $s=1$. This direction uses only the trapping block. Conversely, apply universal linearizability to the model of Theorem~\ref{thm:realize} for each $\Delta$ and use Lemma~\ref{lem:section}. This implication uses Lemma~\ref{lem:puncture}. For $s=0$, Theorems~\ref{thm:main} and~\ref{thm:realize} give the two implications in the same order.
\end{proof}

\begin{corollary}\label{cor:jet}
Let $\mathcal F_J$ denote the class of smooth five-dimensional sink germs with formal Taylor series $J$ in fixed coordinates. Write $J_1(u,z)=(0,0,0,0,-z)$ and $J_0=0$. Let $\mathfrak D$ and $\mathfrak H$ denote the smooth types of Schoenflies balls and of homotopy $4$-spheres, respectively. Then
\begin{align*}
 [\,\forall f\in\mathcal F_{J_1}\quad(\mathrm L)_f\,]
 &\ \Longleftrightarrow\
 [\,\forall\Delta\in\mathfrak D\quad\Double\Delta\diff\Sphere^4\,],\\
 [\,\forall f\in\mathcal F_{J_0}\quad(\mathrm L)_f\,]
 &\ \Longleftrightarrow\
 [\,\forall\Sigma\in\mathfrak H\quad\Sigma\diff\Sphere^4\,].
\end{align*}
The equivalences still hold upon restricting the two classes on the left to Euclidean gradient sinks with potentials in $\mathcal G^{>1}$.
\end{corollary}
\begin{proof}
The spectral dimension is fixed by the linear part of the indicated jet. For necessity apply Theorem~\ref{thm:realize}, whose gradient models have exactly these jets. Sufficiency follows from Theorem~\ref{thm:main}.
\end{proof}

\begin{corollary}[Models from punctured Gluck twists]\label{cor:gluck}
Let $S\subset\Sphere^4$ be a smoothly embedded two-sphere presented as the union of two ribbon disks, one of which has undisking number one in the sense of Gabai, Naylor, and Schwartz \cite{GNS}. Write $\Delta_S$ for the Gluck twist along $S$ with an open coordinate four-disk removed. There is a Euclidean gradient sink with Taylor series $(0,0,0,0,-z)$, central trapping domain diffeomorphic to $\Delta_S$, and property $(\mathrm L)$.
\end{corollary}
\begin{proof}
The product construction of Gabai, Naylor, and Schwartz gives $(\Delta_S\times[-1,1])_{\rm sm}\diff\Disk^5$ for this family and shows that $\Delta_S$ is a Schoenflies ball \cite{GNS}. Apply Theorem~\ref{thm:realize} and take the boundary of the rounded product.
\end{proof}

\subsection{Conjugacies preserving a center manifold}\label{subsec:marked}

Fix a local center manifold $C$ of class $C^r$, $3\le r\le\infty$, for a smooth germ with $s=1$. We call $(f,C)$ a pair. Two pairs are conjugate in class $C^r$ off zero if a time-preserving local conjugacy of the kind in \eqref{eq:conjugacy} between their flows carries the germ of the first center manifold onto the second and is a $C^r$ diffeomorphism on the punctured neighborhoods. For the radial target the distinguished hypersurface is $\R^4\times\{0\}$. Finite $r$ allows a center manifold of the regularity supplied by the finite-order center manifold theorem.

\begin{theorem}[Classification with a distinguished center manifold]\label{thm:marked}
For smooth five-dimensional sinks with $s=1$ and chosen $C^r$ center manifolds, two pairs are conjugate in class $C^r$ off zero if and only if their central trapping domains are diffeomorphic. Every smooth type of Schoenflies ball occurs. A pair admits a conjugacy to the radial flow carrying its center manifold to the coordinate hyperplane if and only if its central trapping domain is diffeomorphic to $\Disk^4$.
\end{theorem}

\begin{proof}
Work in the center coordinates of Lemma~\ref{lem:block}. In the rounded product use the same defining functions $a(u)$ and $b(v)=Q(v)/\delta^2-1$, with the single stable coordinate $v$. Rounding only near the corners leaves the face $\partial\Omega\times\{0\}$ unchanged. The resulting section $S$ is transverse to $\{v=0\}$ along this copy of $\partial\Omega$. Reflection $v\mapsto-v$ preserves the rounding and interchanges the two sides. Each closed half is diffeomorphic, as a manifold with boundary, to $\Omega$. Indeed, it consists of the top (respectively bottom) copy of $\Omega$ truncated in its boundary collar, followed by the rounded collar and the straight side down to $v=0$. The latter two pieces form a product collar of $\partial\Omega$, as seen from the single rounding arc in the two normal coordinates of Lemma~\ref{lem:round}. Extending or shortening a product collar gives a diffeomorphism. Consequently the section with its intersection is the smooth pair
\begin{equation}\label{eq:section-pair}
                    (\Double\Omega,\partial\Omega),
\end{equation}
where $\partial\Omega$ is the common boundary of the two copies. Applying the original center chart gives a $C^r$ transverse section of this pair type. Keeping this embedding preserves its intersection with $C$.

Flow coordinates based on this section are $C^r$, since the original flow is smooth. On a block compactly contained in the center chart, local invariance and uniqueness identify the piece of $C\setminus\{0\}$ in these coordinates with $(S\cap C)\times(0,\infty)$. One may follow the orbit backwards up to the boundary inside the chart, where $C$ is a closed graph. If $\Omega_1\diff\Omega_2$, a diffeomorphism of the domains induces a diffeomorphism of their doubles with their common boundaries. To see smoothness at the seam, use a collar on the first domain and its image collar on the second; collar uniqueness identifies these doubles with the prescribed ones. The map between flow coordinates takes $(p,t)$ to $(\psi(p),t)$ with this section diffeomorphism $\psi$. It extends continuously and bijectively at zero with continuous inverse by uniform attraction.

Conversely, apply a given pair conjugacy to a sufficiently small section of the first pair. The image is a $C^r$ trapping section of the second flow and its intersection with the second center is the image of the first intersection. Time of passage compares it with a product section of the second pair, preserving intersections by local invariance. For sections which are not nested, first flow the smaller chosen block far enough forward as in Lemma~\ref{lem:section}. A diffeomorphism of section pairs carries the closure of either complementary component to the closure of such a component. Each closure has the type of its respective $\Omega$. A $C^r$ diffeomorphism of these smooth compact domains implies a smooth one \cite[Ch.~2]{HirDT}. For the radial target the round sphere and its equator have two standard disk halves, giving the last equivalence. Realization of every $\Omega$ follows from Theorem~\ref{thm:realize} with $C=\{z=0\}$.
\end{proof}

\begin{corollary}[The smooth Schoenflies problem]\label{cor:marked-ss}
The following assertions are equivalent.
\begin{enumerate}
\item Both closed sides of every smoothly embedded $\Sphere^3\subset\Sphere^4$ are diffeomorphic to $\Disk^4$.
\item Every pair in Theorem~\ref{thm:marked} admits the stated hyperplane-preserving radial conjugacy, for every available $r$.
\item Every model \eqref{eq:model} of Theorem~\ref{thm:realize} with $v\in\mathcal G^{>1}$ admits a radial conjugacy smooth off zero that commutes with the standard reflection $(u,z)\mapsto(u,-z)$.
\end{enumerate}
\end{corollary}
\begin{proof}
The first assertion and Theorem~\ref{thm:marked} give the second. Under the first assertion, choose an identification of the upper half of the symmetric product section in the model with a closed hemisphere. Use reflection collars at the equators on both sides. The identification can be chosen to be the product of its boundary map and the identity in these collars by collar uniqueness. Reflecting it to the lower half gives a smooth equivariant section diffeomorphism. Formula~\eqref{eq:h} is equivariant because both flows commute with reflection. This proves the third assertion. An equivariant conjugacy carries the fixed hypersurface to the fixed hypersurface. Thus either the second or the third assertion forces $\Delta\diff\Disk^4$ for every realized ball. Theorem~\ref{thm:realize} realizes either side of each embedding in the indicated gradient class.
\end{proof}

For the models in Corollary~\ref{cor:gluck}, the ordinary radial conjugacy exists unconditionally. A conjugacy preserving their plane $z=0$ exists precisely when the specified punctured Gluck twist is a standard four-disk. Thus the two questions for a particular model can be stated separately even when the smooth type of the punctured twist is unknown.

\subsection{Morse heights on a trapping boundary}\label{subsec:morse-trap}

The preceding classification reduces conjugacy to recognizing the smooth type of a compact section or its marked half. A height function on an embedded boundary supplies geometric conditions for this recognition.

In Euclidean coordinates let $h_e(x)=\langle e,x\rangle$ for a unit vector $e$.
Only one trapping boundary and one direction are needed in each test below.
The geometry in a fixed chart may change when the boundary is moved along the flow.

\begin{lemma}\label{lem:four-morse-trap}
A smooth homotopy four-sphere $X$ admitting a Morse function with at most four
critical points is diffeomorphic to $\Sphere^4$.
\end{lemma}

\begin{proof}
The number of critical points is even since $\chi(X)=2$. With two critical
points, $X$ is the union of two four-balls along their boundaries. Every
diffeomorphism of $\Sphere^3$ extends over $\Disk^4$ by Cerf's theorem.
With four critical points there are three even-index and one odd-index points.
If there are two minima, connectedness requires an index-one handle joining
their two zero-handles. Their union is a ball and the remaining handle caps it.
Two maxima give the same argument after reversing the function. Otherwise
there is one minimum, one maximum and one index-two point. On reversing
the function if necessary, the remaining point has index one. The resulting
handle decomposition has one two-handle and no three-handles. Standardness
then follows from Scharlemann's Corollary~2.2, a consequence of Gabai's
Property~R theorem \cite[Corollary~2.2]{Scharlemann}.
\end{proof}

Huang \cite{HuangFour} obtains a topological sphere conclusion
with four critical points. For rectified embeddings of genus three
see \cite[Corollary~8.2]{Scharlemann}. The next argument also uses
the two sides of a boundary tangency as in
\cite[Lemma~4.4]{Scharlemann}.

\begin{proposition}\label{prop:height-trap}
Let $f$ be a smooth five-dimensional sink.
\begin{enumerate}
\item Suppose a smooth trapping boundary $S$ admits a Morse height $h_e|_S$
with at most four critical points. Then $(\mathrm L)_f$ holds.
\item Suppose $s=1$ and let $\Omega\subset\R^4$ be a central trapping domain
as in Theorem~\ref{thm:main}. Write $\nu$ for its outward unit normal.
Suppose $h_e|_{\partial\Omega}$ is Morse. If
\[
       \min\bigl\{\#\nu^{-1}(e),\,\#\nu^{-1}(-e)\bigr\}\le3,
\]
then $\Omega\diff\Disk^4$. In particular, at most eight critical points
in total suffice. The chosen center manifold can be sent to the coordinate
hyperplane by the conjugacy of Theorem~\ref{thm:marked}.
\end{enumerate}
\end{proposition}

\begin{proof}
Every full trapping boundary is a homotopy four-sphere by the section and
classification results above (a double of a contractible domain with
boundary $\Sphere^3$ is a homotopy four-sphere). The first conclusion
follows from Lemmas~\ref{lem:four-morse-trap} and~\ref{lem:section}.

For the second conclusion, sweep the compact domain $\Omega$ by sublevels
of $h_e$. The height has no interior critical points. At a critical point
of its boundary restriction there are inward collar coordinates $(y,t)$,
$t\ge0$, in which $h_e=c+Q(y)\pm t$, with $Q$ a nondegenerate quadratic
form in three variables. For the plus sign, rounding the sublevel corners
attaches a handle of index $\operatorname{ind}Q$. For the minus sign the
change is a collar. This is the boundary Morse handle rule. Distinct
critical values can be achieved by a small perturbation preserving the
normal signs and the absence of interior critical points. The plus sign
corresponds to $\nu=-e$. Sweeping with $-h_e$ interchanges the two normal
directions. Consequently $\Omega$ has handle descriptions with exactly
$\#\nu^{-1}(-e)$ and $\#\nu^{-1}(e)$ handles, respectively. Both counts
are odd since $\chi(\Omega)=1$. If their sum is at most eight, the smaller
is at most three.

Choose a description with at most three handles and cap $\partial\Omega
\diff\Sphere^3$ with a standard four-ball. The resulting closed manifold
$X$ has at most four handles. It is simply connected by van Kampen and is
a homology four-sphere by Mayer--Vietoris, so it is a homotopy four-sphere.
Lemma~\ref{lem:four-morse-trap} gives $X\diff\Sphere^4$. The cap is a
smoothly embedded standard disk. By Palais's disk theorem~\cite{Pal}, it
can be carried onto a round disk by an ambient diffeomorphism. Its closed
complement $\Omega$ is therefore a standard disk. Theorem~\ref{thm:marked}
now applies.
\end{proof}

If the chosen trapping boundary is a regular level $A=d$ of a defining
function with the domain on its lower side, its height critical points
solve $A(x)=d$ and $\nabla A(x)=\lambda e$. In coordinates $x=(y,t)$
with $e$ the last coordinate vector these equations are $A=d$ and
$D_yA=0$. At each solution the Morse condition is
$\det D^2_{yy}A\ne0$, and the sign of $\partial_t A$ distinguishes the
two normal directions. Thus the test uses derivatives on a single compact
level, where the strict trapping inequality is $dA(f)<0$ (or $dA(g)<0$
for the reduced field $g$).

\begin{corollary}\label{cor:gradient-fibers-trap}
In the central setting of Proposition~\ref{prop:height-trap}, suppose
$\Omega$ is a compact local sublevel of a smooth function $V$, with
$V=d$ on $\partial\Omega$, $V<d$ in the interior, and zero as its only
critical point. If a sequence of regular values $a_j\to0$ of $\nabla V$
satisfies $\#\{x\in\Omega:\nabla V(x)=a_j\}\le3$, then
$\Omega\diff\Disk^4$ and the marked conjugacy exists.
\end{corollary}

\begin{proof}
Choose a smooth cutoff $\eta$ supported in $\Int\Omega$ and equal to one
on a neighborhood of zero. The gradient of $V$ is bounded away from zero
on the complement of a smaller such neighborhood. Hence, for all large
$j$, the perturbed function $V-\eta(x)\langle a_j,x\rangle$ has no
critical points there. Near zero its critical points solve
$\nabla V=a_j$ and are nondegenerate by regularity. The perturbed function
agrees with $V$ on the outer collar and has at most three critical points.
Use $V$ as a collar coordinate at the boundary and extend the function
over a standard cap with one maximum, using a radial function increasing
from the seam to the center of the cap. The capped homotopy four-sphere
has a Morse function with at most four critical points. The conclusion
follows as in Proposition~\ref{prop:height-trap}.
\end{proof}

\subsection{A standard trapping disk without a definable weak function}\label{subsec:outward-ray}
A weak Lyapunov function is a continuous positive definite
function that is nonincreasing along forward orbit segments.
Here definability is tested in the given Euclidean coordinates. A positive definite continuous function definable in any o-minimal expansion is strictly increasing on a sufficiently short positive coordinate ray. Indeed its restriction has a limit of zero at the origin and is positive elsewhere, so the o-minimal monotonicity theorem excludes both constancy and decrease on the initial interval. Thus short forward orbit segments running outwards along that very ray, at radii tending to zero, obstruct every such certificate. Smooth gradient trajectories with complicated directional behavior have been studied even for convex objectives \cite{DHL}. For a differentiable convex objective with minimum at zero, convexity gives $x\cdot\nabla V(x)\ge V(x)-V(0)$ and hence a quadratic weak certificate. We use exact outward orbit segments to obtain an obstruction to \emph{all} continuous definable weak certificates.

\begin{theorem}[A single gradient preimage without an o-minimal certificate]\label{thm:outward-ray}
For every $n\ge2$ there exists a $C^\infty$ potential $v$ on $\R^n$, flat at its isolated strict minimum at zero, with the following properties.
\begin{enumerate}
\item The Euclidean gradient field $-\nabla v$ has a sink at zero, with round strictly inward spheres at radii tending to zero.
\item In the given coordinates it has no continuous positive definite weak Lyapunov germ definable in any o-minimal expansion of the ordered real field.
\item There is a sequence of regular values $a_j\to0$ for the gradient map on a fixed neighborhood of zero such that each fiber consists of one point.
\end{enumerate}
\end{theorem}

\begin{proof}
Put $b(r)=\exp(-1/r^2)$ for $r>0$, $b(0)=0$. Write $e_1$ for the first coordinate vector, $r_j=2^{-j}$ and $\eta=1/10$. In the mutually disjoint balls $B_j=B(r_je_1,\eta r_j)$ put rescaled copies of a fixed smooth diffeomorphism of the unit ball. In the first two coordinate directions it rotates through an angle $\pi\chi(|y|^2)$, leaving the other coordinates fixed. Choose $\chi=1$ on $[0,1/16]$ and $\chi=0$ on $[1/4,\infty)$. This map preserves $|y|$ and has a smooth inverse given by the opposite angle. Let $H$ equal these copies on $B_j$, the identity elsewhere, and fix zero. Then $H$ and its inverse are homeomorphisms, smooth off zero. Their derivatives of order $l\ge1$ on $B_j$ are bounded by $C_l r_j^{1-l}$ by rescaling, and their first derivatives have uniform upper bounds. Set
\[
                        v(x)=b(|H^{-1}(x)|).
\]
On each $B_j$, $|H^{-1}x|$ lies between $(1-\eta)r_j$ and $(1+\eta)r_j$. The chain rule bounds each derivative of $v$ by a fixed power of $r_j^{-1}$ times $\exp(-1/((1+\eta)r_j)^2)$, with the power depending only on the derivative order. Off the balls the same flat estimates hold for the radial potential. All derivatives extend by zero at the origin, proving smoothness and flatness. Since $H$ is a diffeomorphism off zero and $b'>0$, there are no other critical points. Small sublevels are compact and strict descent gives asymptotic stability.

On $|t-r_j|<\eta r_j/4$, $H^{-1}(te_1)=(2r_j-t)e_1$ and its derivative is rotation through $\pi$ in the first two directions. Thus $-\nabla v(te_1)=b'(2r_j-t)e_1$. Nontrivial forward segments stay on the ray and traverse part of this interval outwards. For any proposed definable weak certificate take $j$ so large that the interval lies in its strictly increasing restriction to the ray. The weak trajectory inequality gives a contradiction.

Take $\rho_j=3r_j/4$, between the balls of consecutive scales. Near $|x|=\rho_j$ the field is radial and strictly inward. The singular values of $DH^{-1}$ on all altered balls lie in $[c,C]$ for fixed $0<c<C$. With $a_j=b'(\rho_j)e_1$, possible preimages in those balls are excluded as follows. Work in a sufficiently small fixed ball where $b'$ is increasing ($b'(r)=2r^{-3}\exp(-1/r^2)$). At scales $i\le j$ the gradient norm on $B_i$ is at least $c b'(0.9r_j)$, while at scales $i>j$ it is at most $C b'(0.55r_j)$. The ratios of these two bounds to $b'(0.75r_j)$ tend to infinity and zero, respectively, by the explicit exponential. Choose the fixed outer radius in a gap so that all affected balls in the neighborhood lie in the monotonicity range. In the unaltered region the sole solution is $\rho_j e_1$, and its radial and tangential Hessian eigenvalues $b''(\rho_j)$ and $b'(\rho_j)/\rho_j$ are positive. This proves the claimed regularity and uniqueness for all sufficiently large $j$.
\end{proof}

For $s=0$ use the construction in $\R^5$. For $s=1$ take $v$ in $\R^4$ and add $w^2/2$ to the potential. On $w=0$ the reduced field is exactly $-\nabla v$, and any definable weak function for the full system would restrict to one there. A gap sphere in the center bounds a round trapping disk, and the single-preimage calculation verifies Corollary~\ref{cor:gradient-fibers-trap} on a small sublevel bounded by such a sphere. Indeed $H$ preserves the ball bounded by each gap sphere. The central type is independent of the chosen center manifold by Corollary~\ref{cor:center}. The marked conjugacy follows for every center manifold covered by Theorem~\ref{thm:marked}. In both spectral cases the unaltered radial model has the same Taylor series and admits the strict polynomial certificate $|x|^2$ (with $w^2$ added in the product). Thus even for smooth gradient sinks of standard section type the entire Taylor series can fail to detect existence of a continuous definable weak certificate.

\subsection{Local levels of gradient potentials}
Let $V(0)=0$ be an isolated critical strict minimum. Choose a closed coordinate ball $\overline B_r$ on which $0$ is the only critical point and $V>0$ off zero. For $0<d<\min_{\partial B_r}V$ a \emph{small local level} means the boundary of the component containing $0$ in $\{x\in\overline B_r:V(x)\le d\}$. This is the entire level in the ball: any other sublevel component would lie in the interior and would have an interior minimum at another critical point. Regularity of the level ensures that every level point has sublevel interior on one side. Reducing $r$ leaves sufficiently small such levels unchanged.

\begin{corollary}\label{cor:gradient}
For a smooth potential in $\R^5$ with an isolated critical strict minimum at $0$, put $j=\operatorname{rank}D^2V(0)$. If $j\ge2$, all sufficiently small positive local levels are diffeomorphic to $\Sphere^4$. Over potentials of rank one their possible smooth types are exactly the doubles of Schoenflies balls. Over potentials of rank zero they are exactly the smooth homotopy four-spheres.
\end{corollary}
\begin{proof}
The Hessian is positive semidefinite, so $j$ is the stable spectral dimension for $-\nabla V$. The small compact sublevels form shrinking trapping neighborhoods, and $\dot V=-|\nabla V|^2$ gives asymptotic stability. Apply Theorem~\ref{thm:main}. In rank one the model potential is $v(u)+z^2/2$. In rank zero use $\widehat V$ from the flat realization. In both cases the regular potential levels and the constructed trapping boundary have the same smooth type by Lemma~\ref{lem:section}.
\end{proof}

Kamiyama's Theorem~A \cite{Kam} gives the homeomorphism type $\Sphere^4$ in dimension five under its closed-manifold and isolated-minimum hypotheses. The corollary specifies smooth types for local germs according to Hessian rank. Freedman's theorem \cite{Fre} gives the common homeomorphism type for the smooth homotopy spheres occurring here.

If the flow is complete in both time directions on its basin $\mathcal B$, a local conjugacy obtained from a transverse section extends to a homeomorphism $\mathcal B\to\R^5$, smooth with smooth inverse away from the equilibrium. Each orbit in $\mathcal B\setminus\{0\}$ meets the trapping boundary, and backward completeness makes all times $t\in\R$ available in \eqref{eq:h}. See also \cite{KS}.

\subsection{Circle actions on the punctured basin}\label{subsec:circle}

A second application detects a standard section from symmetry of the oriented orbits. The passage from a local orbital action to an action on the compact section is the dynamical step.

An orbital circle action here is a continuous $\Sphere^1$-action on an invariant neighborhood of the equilibrium which fixes zero, is jointly smooth off zero, and maps oriented solution arcs onto oriented solution arcs. It is nontrivial as a germ if it does not act trivially on any neighborhood of zero. A symmetry of the flow, which preserves time as well, is a special case.

\begin{theorem}[Circle criterion in dimension five]\label{thm:circle}
For a smooth five-dimensional sink the following are equivalent.
\begin{enumerate}
\item It has property $(\mathrm L)$.
\item It admits a nontrivial orbital circle action as a germ.
\item It admits such a circle action commuting with the flow.
\end{enumerate}
In particular, a smooth nontrivial local circle symmetry of the oriented trajectories suffices in either exceptional spectral class $s=0,1$.
\end{theorem}
\begin{proof}
A radial conjugacy pulls the rotations of a coordinate two-plane back to the given sink. They commute with the flow, act nontrivially in each neighborhood, and have the stated continuity and punctured smoothness. This proves the third assertion from the first, and the third implies the second.

Conversely let $g$ range over the circle and $dg$ be its normalized Haar measure. Choose a smooth strict positive definite Lyapunov function $A$ and shrink to a circle-invariant neighborhood on which $A(gx)$ is defined for every $g$. Such neighborhoods form a basis by compactness and continuity at the fixed point. The average
\[
                             B(x)=\int_{\Sphere^1} A(gx)\,dg
\]
is invariant, continuous and positive definite, and smooth off zero. For $x\ne0$, preservation of the oriented orbit line gives $Dg_x f(x)=a(g,x) f(gx)$ with $a(g,x)>0$. Differentiation under the integral on compact punctured sets gives $dB(f)<0$. Choose a small positive local level $S$ of $B$ in a ball compactly inside the common neighborhood. Its sublevel component at zero can be taken circle-invariant: start with a smaller invariant neighborhood inside the ball and choose the level below the positive minimum of $B$ on the closed region between that neighborhood and the boundary of the ball. The component and its translates then coincide. The compact smooth boundary $S$ represents $\typ(f)$.

If the circle acted trivially on $S$, each point on a positive orbit from $S$ would be sent to the same oriented orbit. On that orbit $B$ decreases strictly, and its value is preserved by every group element. The point would be fixed. The flow product then makes the action trivial on a neighborhood of zero, contradicting the hypothesis. Factoring out the finite kernel gives an effective smooth circle action on $S$. Wilson's section theorem \cite{W67} makes $S$ a smooth homotopy four-sphere. The smooth circle-action classification of Fintushel and Pao, with the three-dimensional Poincar\'e theorem \cite{Fint,Pao,Per}, gives a connected sum of copies of $\Sphere^4$, $\mathbb{CP}^2$ with either orientation, and $\Sphere^2\times\Sphere^2$ for a closed simply connected smooth four-manifold with an effective circle action. Since $H_2(S;\mathbb Z)=0$, only $\Sphere^4$ can occur here. Lemma~\ref{lem:section} proves the first assertion.
\end{proof}

This argument uses the underlying smooth manifold of the section. It gives an ordinary time-preserving conjugacy for the given orbital symmetry. The commuting action supplied by the equivalence is obtained from a choice of round parametrization. As an example with $s=0$, the polynomial field on $\mathbb C^2\times\R$ given by
\[
   \dot z_j=(i\omega_j-|z_j|^2)z_j\ (j=1,2),\qquad \dot q=-q^3
\]
has independent rotations in the two complex coordinates; decay of the two moduli and of $|q|$ proves attraction. More generally the implication from an orbital circle action requires no formula for a Lyapunov function and allows nonlinear interactions consistent with the action.

\subsection{External inputs and regularity}
The local theorem of Kvalheim and Sontag and Wilson's converse theorem apply on the smooth coordinate space of the reduced field; only Wilson's basin version uses the complete cutoff extension. In the exceptional central dimension $c=4$, the classification of its three-dimensional boundary enters through Perelman. Mazur's theorem applies to an embedded standard three-sphere in the standard four-sphere, while Hirsch's theorem starts from an arbitrary closed smooth homotopy four-sphere. Neither realization uses standardness of a double or the smooth four-dimensional Poincar\'e conjecture. Freedman's theorem describes the underlying topological manifold and is not needed to turn a homeomorphism of sections into a diffeomorphism. The construction of the block needs a $C^3$ center chart and a $C^2$ coordinate field. The assumption $f\in C^\infty$ gives smooth time-of-flight coordinates at the final step and permits the higher-order center graphs used below. 

\section{A rotating normal plane in dimension four}\label{d:top}
The central trapping domain in Theorem~\ref{thm:main} is a
smooth domain in four-dimensional coordinates. To determine its
smooth type it is enough to find a surface germ in those coordinates
with the transverse rotation in the next theorem. The surface may
have only one continuous derivative. Write $B^j=\Int\Disk^j$.

\begin{theorem}[One invariant surface suffices]\label{d:rot}
Let $g$ be a $C^1$ sink in $\R^4$ and let a locally invariant $C^1$
surface through zero be given. Suppose the map induced by $Dg(0)$ on
the real two-dimensional quotient by its tangent plane has a conjugate
pair of nonreal eigenvalues. Then all sufficiently small smooth trapping
domains are diffeomorphic to $\Disk^4$.
\end{theorem}

\begin{proof}
\emph{The ambient angle.}
Choose linear coordinates $(w,z)\in\R^2\times\C$ with surface
$z=h(w)$, $h(0)=0$, $Dh(0)=0$. Write $\zeta=z-h(w)$.
The quotient block can be taken to be multiplication by $a+ib$, $b>0$.
Subtract the invariance equation at $(w,h(w))$ from the equation for
$\dot\zeta$. The mean value formula in $z$ gives
\[
  \dot\zeta=(a+ib)\zeta+o(1)|\zeta|,\qquad
  \frac{\dd}{\dd t}\arg\zeta\ \ge b/2
  \quad(\zeta\ne0)
\]
in a small neighborhood. The error is uniform even arbitrarily close
to the surface. Its estimate uses only continuity of $Dh$. In the
flattened coordinates the plane $P=\{\zeta=0\}$ is invariant and
the local flow is $C^1$ by conjugation. We use only this flow and the
continuous field generating it. Write $\theta=\arg\zeta$ as a circle
coordinate of period $2\pi$.

\emph{The binding is an unknot.}
Take an arbitrarily small trapping domain $D$ in these coordinates,
with smooth boundary $S$. To obtain it one can use the local
linearization theorem in dimension four \cite[Theorem 1]{KS} in the
original chart with target matrix $-I_4$, take the inverse image of a sufficiently small round
ball and smooth its $C^1$ boundary in the flattened chart. Indeed that
theorem applies to a locally uniquely integrable $C^1$ field at an
asymptotically stable equilibrium on an open set. The image of the conjugacy is open by invariance of domain
and the inverse is $C^1$ off zero. Equivalently a strict converse
Lyapunov function gives such a domain. For smoothing, approximate
a $C^1$ defining function on a compact collar in $C^1$, using a smooth
transverse vector field for collar lines. The derivative on these
lines keeps its sign, giving a unique graph with the same inside and
with the strict inward inequality. This gives a $C^1$ diffeomorphism
of domains. In particular $S$ is a smooth $3$-sphere, using smooth
approximation of $C^1$ diffeomorphisms \cite{HirDT}.

Every point of $D\setminus\{0\}$ reaches $S$ in finite backward time.
Indeed the attraction of $D$ to zero is uniform by stability and
compactness, precluding a complete negative semiorbit in $D$ through
a nonzero point. The strict inward sign gives positive invariance
and prevents a second crossing. Thus the flow gives a product of pairs
\[
 (D\setminus\{0\},(D\cap P)\setminus\{0\})
       \simeq (S,K)\times[0,\infty),\qquad K=S\cap P .
\]
Here and below the product is by a $C^1$ diffeomorphism, using the
transverse hitting time. The intersection with $P$ is transverse
since the velocity on $P$ is tangent to $P$ and transverse to $S$.
Each component of $K$ flows into a common punctured plane disk
about zero inside $D$. This disk is connected, so the product shows
that $K$ is one circle. In particular $D\cap P$ is a plane disk.

Push $S\setminus K$ forward by a single sufficiently large time into
a small round ball $B\subset\Int D$ about zero with its plane removed.
Following by inclusion and the product retraction to $S\setminus K$
gives the identity. Thus $\pi_1(S\setminus K)$ injects into
$\pi_1(B\setminus P)=\Z$. A small meridian has degree one under
$\theta$, so the group is infinite cyclic. By the classical unknot
criterion $K$ is the unknot in $S^3$. Indeed the preferred longitude
dies in the abelianization and hence in this group. Dehn's lemma in
the compact exterior gives an embedded disk, extended to $K$ across
the tubular neighborhood \cite{Pap}.

\emph{Moving the section only forward.}
There is a disk open book $\beta:S\setminus K\to\R/2\pi\Z$ with
binding $K$ and $\beta=\theta$ near $K$. Here are details of the
framing. The restriction of $\zeta$ to $S$ is a submersion along
$K$ and gives normal disk coordinates there. The longitude at
constant $\theta$ has degree zero, hence is the preferred longitude
because $\theta$ induces an isomorphism on $H_1$ of the exterior.
Identify the pair with the standard unknot in the unit sphere in
$\C^2$, choosing the sign of the meridian. The standard angular
fibration has the same preferred longitude. The difference of the
two oriented normal framings has winding zero. By tubular neighborhood
uniqueness and isotopy extension \cite{HirDT}, the identification can
therefore be made to agree with the given normal disk coordinates on
a smaller tube. Pull back the standard angular fibration. Each closed
page is a disk.

The circle difference $\beta-\theta$ has degree zero on the generating
meridian and admits a smooth real lift $d$, taken zero near $K$.
We need the lift to be nonnegative and still zero near $K$. Choose a
smooth cutoff $\chi$ rising from zero to one within the tube where
$d=0$, depending there only on $|\zeta|$ and constant one outside.
Replace $\beta$ by $\beta+2\pi n\chi$ modulo $2\pi$, and $d$ by
$d+2\pi n\chi$, for an integer $n$ sufficiently large. This is still
a disk open book, since the change in the tube is the pullback by
the twist $\theta\mapsto\theta+2\pi n\chi$ there. It is the identity
near both ends of the tube.

Let $\Phi_t$ denote the flattened flow. For $p\in S\setminus K$ take
the unique nonnegative $T(p)$ for which the lifted increase of
$\theta$ along $\Phi_{[0,T(p)]}(p)$ is $d(p)$. It exists since
the trajectory remains in $D$, avoids $P$ by uniqueness, and its
angular speed is bounded below. It is bounded by $2\max d/b$ and
is $C^1$ by the implicit function theorem, using local lifts of
the angular difference of the endpoints. Extend it by zero on the
tube where $d=0$ near $K$. The new section
\[
                 S'=\{\Phi_{T(p)}(p):p\in S\}
\]
is an embedded transverse graph in the flow product. The inside
$D'$ is $C^1$ diffeomorphic to $D$, as one sees by replacing the
time coordinate $t$ by $t+\eta(t)T(p)$, with $\eta(0)=1$, $\eta$
zero for large $t$, and $|\eta'|\max T<1$. This change is the identity
near zero. On $S'$ the ambient angle now gives precisely the chosen
disk open book. The section agrees with $S$ near the binding. Smooth
it in $C^1$ off a smaller tube. The submersion property of the angle
is open on the compact remainder, and the pages remain disks.
For instance interpolate the close graphs over a collar, fix the
tube, and lift the interpolation parameter in each angle level
using the nonvanishing angular differential on the sections.
This identifies the pages throughout the interpolation. We keep
the notation $D',S'$ for the smoothed pair.

\emph{Filling the pages in three dimensions.}
For each angle $\vartheta$ the half-space
$H_\vartheta=\{(w,t e^{i\vartheta}):t\ge0\}$ is a copy of $\R^3_+$.
The boundary of $D'\cap H_\vartheta$ consists of the plane disk
$E=D'\cap P$ and the closed page on $S'$, glued along $K$.
There are no other components, since the boundary is connected and
a compact codimension-zero component cannot be boundaryless in
$\R^3$. After corner rounding this is a smooth two-sphere in
$\R^3$. The smooth three-dimensional Schoenflies theorem gives
a three-ball, with $E$ a marked boundary disk \cite{Hat}.

We include the relative trivialization argument, since a separate
three-ball for each angle would not by itself prove the assertion.
First straighten the family near $E$. For small $|\zeta|$, the
intersection of $S'$ with the plane of fixed $\zeta$ is a single
normal graph over $K$ in the $w$-plane, smoothly depending on
$\zeta$, by compactness and transversality. A translation in the
normal collar with a cutoff straightens these graphs simultaneously,
leaving $\zeta$ fixed. Thus the domain near the plane is
$E\times\{|\zeta|<\epsilon\}$ in smooth coordinates.
Replace $\zeta$ by $(t,\vartheta)$ with $t\ge0$ and keep the angle
even at $t=0$. The resulting compact manifold with corners fibers
over the circle with the above three-balls as fibers. In fact the
angle projection is a submersion on all faces and their intersection.
Lift $\partial_\vartheta$ by a smooth field tangent to all boundary
faces, equal to $\partial_\vartheta$ on the product collar of the
bottom disk. Such lifts are obtained in submersion charts and patched
by a partition of unity. Integration gives the mapping torus of a
diffeomorphism of a three-ball fixed on that collar.

This monodromy is isotopic to the identity relative to a smaller
bottom collar. Its restriction to the other boundary disk is isotopic
to the identity relative to the rim by the disk theorem of Smale
\cite{Smale}. Extend this isotopy using a collar, then straighten
the boundary collar of the resulting boundary-fixing map. The
remaining assertion is path connectedness of
$\operatorname{Diff}(\Disk^3\ \mathrm{rel}\ \partial\Disk^3)$
\cite{HatSmale}. One can work on a rounded ball with the corners contained
in the fixed collar. The isotopy can be fixed on a smaller collar
by the relative collar theorem. Consequently the bundle is a product
relative to $E\times[0,\epsilon')$.

Finally identify one fiber, with its bottom collar, with the half
three-ball cut from the standard four-ball by a fixed angle, its
bottom collar straightened in the same manner. Such an identification
exists by the marked three-ball description, disk isotopy on the
boundary sphere, and collar uniqueness. In more detail one first
carries the marked disks to one another on the boundary sphere by
isotopy, extends that isotopy, and uses the induced disk map on
the product collar. The product identification therefore descends
under $(w,t,\vartheta)\mapsto(w,t e^{i\vartheta})$ smoothly at
$t=0$, where it is a disk diffeomorphism times the identity in
the normal plane. Undoing the collar straightenings gives
$D'\cong\Disk^4$.

Nested trapping domains differ by a collar, by using the transit
time between their boundaries along each orbit. For two domains
use a third inside both. Returning to the original chart and smoothing
$C^1$ diffeomorphisms of smooth compact domains \cite{HirDT}
finishes the proof.
\end{proof}

\section{Invariant disks for distinct imaginary frequencies}\label{add:freqs}
We now construct the surface used in Theorem~\ref{d:rot}.
In directional charts the variable $s$ denotes the negative
logarithm of the radius. The stable spectral dimension is one
throughout this construction.

\begin{theorem}[Distinct frequencies]\label{d:main}
Let $f$ be a real analytic sink germ on $\R^5$ with spectrum
\[
 -\lambda,\quad \pm i\omega,\quad \pm i\nu,\qquad
             \lambda>0,\quad 0<\nu<\omega .
\]
Then the flow on a sufficiently differentiable local center manifold has
arbitrarily small trapping domains diffeomorphic in center coordinates to
$\Disk^4$. Every sufficiently small smooth trapping section of the full
field is diffeomorphic to $\Sphere^4$, and $(\mathrm L)_f$ holds.
The same conclusions hold for smooth sinks if the formal radial equation
on the higher-frequency axis has a nonzero term of finite order in a
successive normal form as in Section~\ref{d:unequal}.
\end{theorem}

\subsection{A two-dimensional integral estimate}\label{d:linearSection}
We give the analytic part separately. It ensures that the surface
required in Theorem~\ref{d:rot} really exists even in the presence of
a resonant conjugate-linear term. We work with real variables and
$\rho=e^{-s}$ as $s\to+\infty$. A convergent Laurent series below
has finite principal part. All matrix norms are Euclidean operator
norms.
\begin{lemma}\label{d:linear}
Let $M(s)$ be a real $2\times2$ matrix with entries convergent
Laurent series in $\rho^{1/q}$ for some positive integer $q$.
There is an invertible real matrix $H(s)$ such that
\[
  \widehat M=H^{-1}MH-H^{-1}H'=D(s)+E(s),\qquad \sup_{s\gg1}\|E(s)\|<\infty .
\]
The matrix $D$ is either real diagonal with Laurent entries after
a possible further square root, or $a(s)I+b(s)J$ with such real
entries and $J$ the standard skew rotation. Both $H$ and $H^{-1}$
are $O(e^{hs})$ for some finite $h\ge0$. If $M$ is scalar plus a
skew rotation, or is bounded, take $H=I$.
For all sufficiently large $p$ and sufficiently large $S=S(p)$ the
operator $\partial_s-\widehat M$ has a bounded right inverse on
continuous forcing on $s\ge S$ in the norm
\[
     \|v\|_p=\sup_{s\ge S} e^{ps}|v(s)|.
\]
It acts also on functions of an extra variable $\xi$, with the
same estimate including one continuous $\xi$ derivative, when
the functions are periodic, antiperiodic, or obey the same fixed
rotation after a period in the scalar-plus-skew case. The bound
can be chosen independent of further increases of $S$.
\end{lemma}

\begin{proof}
A diagonal matrix already suffices. Otherwise after a possible
permutation write $M=\left(\begin{smallmatrix}a&b\\ c&d\end{smallmatrix}\right)$
with $b$ nonzero for large $s$. For the homogeneous system $y'=My$,
put $Y=y_1$. Then
\[
   Y''=h_1Y'+h_0Y,\quad
   h_1=a+d+b'/b,\quad h_0=a'+bc-a(d+b'/b).
\]
Use the coordinates $Y$ and $V=(a-h_1/2)y_1+b y_2$. Their matrix is
\[
 \begin{pmatrix}h_1/2&1\\ \Delta&h_1/2\end{pmatrix},
 \qquad \Delta=h_0+h_1^2/4-h_1'/2.
\]
If $\Delta$ is bounded, the off-diagonal part goes into $E$.
Otherwise set $V=\sqrt{|\Delta|}\,W$ on the tail where $\Delta$
has constant sign. The logarithmic derivative of this scale is bounded.
The remaining off-diagonal part is a scalar times a constant real
symmetric matrix or a constant skew matrix. A constant orthogonal
change diagonalizes the symmetric case. All changes and inverses
have at most a fixed power of $\rho^{-1}$ as growth. These are
changes of the first-order system. No differentiation of its forcing
is required.

Conjugate by multiplication by $e^{ps}$. Each real scalar rate of
$D+pI$ is at least $p/2$ or at most $-p/2$ throughout a sufficiently
late tail, since each rate of $D$ has a finite or infinite limit.
For the skew block use its scalar real part. On a negative block
integrate from $S$ to $s$ with zero initial data. On a positive block
integrate from $+\infty$ to $s$. The propagator in the integration
direction has norm at most $\exp(-p|s-t|/2)$, as the skew part
gives only rotations. The right inverse for $D$ has norm at most
$4/p$. Take $p$ large enough to absorb the multiplication by $E$
by a Neumann series. All operations commute with $\partial_\xi$
and respect the stated identifications. In the rotation-twisted case
$M$ has scalar-plus-skew form and no noncommuting change is used.
\end{proof}

\begin{remark}\label{d:stability}
The same construction works for a matrix differing by a bounded
error \emph{after} the change of frame, by adding it to $E$.
In particular a fixed Laurent truncation can be used when the
untransformed remainder is $O(e^{-2hs})$. For a formal Laurent
matrix one can select such a finite truncation without circularity.
If both off-diagonals vanish formally use the diagonal frame.
Otherwise use a fixed constant basis with a nonzero formal entry
$b$. The order of $b$, the pole orders of $a,b,c,d$, and an upper
bound for the pole order of $\Delta$ give a bound for $h$ uniform
over all sufficiently long truncations. Indeed $b'/b$ is bounded,
the inverse of the coordinate change to $(Y,V)$ uses $1/b$, and
the square-root scale is used only for unbounded $\Delta$. These
data require only finitely many coefficients. In the scalar-plus-skew
case the truncation is taken within that class.
\end{remark}

\subsection{Realizing a disk from a single direction}\label{d:real}
In a chart of the four-dimensional center space put
\[
  w=\rho e^{i\theta},\qquad z=\rho e^{i\alpha\theta}u,\qquad
  s=-\log\rho,\qquad u\in\C\simeq\R^2.
\]
We use the identification $(\theta,u)\sim(\theta+2\pi,Lu)$ with
$L=e^{-2\pi i\alpha}$, acting as a real rotation. We consider systems
which, in a finite normal form of arbitrarily high order, have equations
\begin{equation}\label{d:form}
  \dot s=A(\rho,u)+R_1,\qquad
  \dot u=B(\rho,u)+R_2,\qquad
  \dot\theta=Q(\rho,u)+R_3 .
\end{equation}
The displayed coefficients without $R_j$ are the finite parts of
fixed formal series in $\rho$ with analytic coefficients in $u$ near
zero. They are equivariant under the identification. The $R_j$ may
depend on $\theta$. On a fixed small $u$-disk they are $O(e^{-Ns})$
through two derivatives in $(s,\theta,u)$ for any prescribed $N$
by taking the normal form sufficiently far. All estimates are on
a tail that may depend on the chosen finite order.

\begin{proposition}[A direction with finite radial order]\label{d:realprop}
Suppose $U=U(s)\to0$ is a formal solution
\begin{equation}\label{d:inv}
     B(\rho,U)=A(\rho,U)\,\partial_s U,\qquad
     A(\rho,U)\sim a e^{-ms},\quad a\ne0,\quad m>0 .
\end{equation}
Allow either of the following types of data.
\begin{enumerate}
\item $U$ is a real two-component formal Puiseux series in $\rho$
with positive orders, including $U=0$. Require $LU=U$.
If $L\ne\pm I$, the transverse linear matrix in \eqref{d:reduced}
below must commute with $L$.
\item $L=I$ and $U$ is a formal series in positive powers
of $\rho^{1/q}$ for a fixed positive integer $q$ with polynomial coefficients in $s$. In this case require
that the transverse matrix in \eqref{d:reduced} stay bounded on
sufficiently long truncations. The leading coefficient $a$ is
constant.
\end{enumerate}
Then a sufficiently high finite chart contains a locally invariant
$C^1$ disk tangent to $z=0$ at the origin. On its punctured part
$\dot s$ has the sign of $a$. At a sink this forces $a>0$.
\end{proposition}

\begin{proof}
\emph{Use the radius as the independent variable.}
Write $U_*$ for a long finite truncation of $U$. On a tube
$|u-U_*|\le e^{-(m+2)s}$ the first equation of \eqref{d:form}
has leading term $ae^{-ms}$ uniformly. Dividing by it gives
\begin{equation}\label{d:reduced}
 \begin{gathered}
 \partial_s u=P(s,u)+r_2(s,\theta,u),\qquad
 \partial_s\theta=q(s,u)+r_3(s,\theta,u),\\
 P=B/A,\quad q=Q/A,\quad M_*=D_uP(s,U_*).
\end{gathered}
\end{equation}
Here $\partial_s$ on the left means differentiation along a
characteristic. The right sides $P,q$ and their first three $u$
derivatives are bounded by $C e^{ds}$ for a fixed $d$ independent
of sufficiently long truncations. For instance one can enlarge $d$
beyond $4m+4$ by the quotient rule. Given any fixed $K$ we can
arrange
\begin{equation}\label{d:small}
  P(s,U_*)-U_*'=O(e^{-Ks}),\qquad
  \|r_2\|_{C^2_{\theta,u}}+\|r_3\|_{C^2_{\theta,u}}=O(e^{-Ks}).
\end{equation}
Indeed the formal identity fixes any prescribed finite number of
coefficients of the first difference. For polynomial coefficients
in $s$ retain extra orders to absorb their growth. The denominators
and their derivatives cost only fixed powers of $e^s$.

For Puiseux data choose a finite Laurent matrix from the formal
$D_uP(s,U)$ and a frame $H$ as in Lemma~\ref{d:linear} and
Remark~\ref{d:stability}. We choose it once so all sufficiently
long truncations have
\[
 H^{-1}M_*H-H^{-1}H'=D+E_*,\qquad \|E_*\|\le C_0
\]
on a sufficiently late tail. Constants here can be fixed independently
of further truncation by retaining a strict extra order in the
remainder and then increasing the starting time. In the bounded
case take $H=I$, $D=0$ (in the application the limit of $M_*$ is
fixed by the finite coefficients up to the denominator order). For $L\ne\pm I$ the commuting matrix is scalar plus skew
and $H=I$. In particular all identifications are respected.

\emph{Separate the angular shear.}
Take $\Theta'(s)=q(s,U_*)$. Seek a family of trajectories indexed
by a real parameter $\xi$ in the form
\[
  u=U_*+H(s)y(s,\xi),\qquad
  \theta=\xi+\Theta(s)+v(s,\xi).
\]
Here $y(s,\xi+2\pi)=Ly(s,\xi)$ and $v$ is periodic in $\xi$.
The unknown $v$ corrects the actual angle. This avoids differentiating
the unknown graph inside a nonlinear term. Write
$\mathcal L y=y'-(D+E_*)y$. The equations are
\begin{align}
 \mathcal L y&=H^{-1}\big(P(s,U_*)-U_*'
     +P(s,U_*+Hy)-P(s,U_*)-M_*Hy+r_2\big),\label{d:int1}\\
 v'&=q(s,U_*+Hy)-q(s,U_*)+r_3.\label{d:int2}
\end{align}
The remainders are evaluated at the indicated actual angle and
actual $u$.

For precision, take the norms of Lemma~\ref{d:linear} including one
$\xi$ derivative. Give $y$ weight $p$ and $v$ weight $b=p-d-h-2$,
where $h$ bounds the frame and its inverse. Take $p$ sufficiently
large for the linear inverse and so that
\[
   b>0,\quad p>d+3h+2,\qquad
   p-h>\max(m+2,d+2).
\]
Then choose $K>p+h+2$ in \eqref{d:small}. These choices only use
finite data. Apply the right inverse of Lemma~\ref{d:linear} to
\eqref{d:int1} and the integral from infinity to $s$ to
\eqref{d:int2}. The latter has norm at most $1/b$ on weight $b$.

Here are the contraction bounds on the unit ball in the maximum
of the two weighted norms. All arguments remain in the tube.
Before integration, the first weighted right side is bounded by
\[
 C\left(e^{-(K-p-h)S}+ e^{-(p-d-3h)S}\right)
\]
in supremum over $s\ge S$. Indeed $Hy$ and its $\xi$ derivative
are $O(e^{-(p-h)s})$, and the Taylor remainder is quadratic
in this size. The second weighted right side is bounded by
\[
 C\left(e^{-2S}+e^{-(K-b)S}\right).
\]
The same bounds, multiplied by the norm of the difference of two
inputs, hold for differences, with possibly larger $C$. For the
first equation use the second and third derivatives of $P$ for
the quadratic remainder and its $\xi$ derivative. For $r_j$
use \eqref{d:small} and $|\partial_\xi\theta|\le2$.
Thus increasing $S$ gives a contraction into the unit ball.
The space of continuous functions of $s$ with values in $C^1$
of a period with the specified endpoint identification is complete
in these weighted norms. The solution is differentiable in $s$
by the integral equations.

\emph{Descent to Cartesian coordinates.}
At fixed $s$ the derivative $1+v_\xi$ is positive, so we can use
the actual $\theta$ in place of $\xi$ and write $u=\widetilde u(s,\theta)$.
We have $\widetilde u=o(1)$ and
$\widetilde u_\theta=O(e^{-(p-h)s})$. At fixed $\xi$ the first
equation of \eqref{d:reduced} gives
\[
  \partial_s u=U_*'+O(e^{-(p-h-d)s})+O(e^{-Ks})=o(1).
\]
The correction for differentiation at fixed $\theta$ has magnitude
at most $C e^{ds}|\widetilde u_\theta|=o(1)$, by the other equation.
Consequently
\[
      z=\rho e^{i\alpha\theta}\widetilde u(-\log\rho,\theta)
\]
is single valued and its Cartesian first derivative in $w$ tends
to zero. This uses $\partial_\rho s=-1/\rho$ and the polar derivative
$\rho^{-1}\partial_\theta$. The graph extends as a $C^1$ disk with
the required tangent. Its punctured part is swept out by solutions
of the actual equations, so local invariance follows. If $a<0$,
points arbitrarily close to zero on the disk reach the fixed circle
$\rho=e^{-S}$ in forward time. The time for each such finite segment
is finite since $|\dot s|$ stays positive there. This contradicts
Lyapunov stability.
\end{proof}

\subsection{Different frequencies, including the 1:2 resonance}\label{d:unequal}
\subsubsection{Finite normalizations and the axial equation}
Use eigen-coordinates $(w,z,\sigma)\in\C^2\times\R$, with $w$
the mode of larger frequency. Successive near-identity polynomial
changes through any finite order leave just the resonant terms
to that order. Indeed at each degree each nonresonant coefficient
is removed by division by its nonzero linear homological divisor.
No estimate uniform in the degree is used. Fix a consistent sequence
of these choices. By taking real parts of the resonance equation,
the two center components have no stable variable in their resonant
monomials and the stable equation has a stable factor in every
resonant term. All retained center terms are equivariant under
\[
             (w,z)\longmapsto(e^{i\theta}w,e^{i\alpha\theta}z),
             \qquad \alpha=\nu/\omega\in(0,1).
\]
There is no resonant forcing of $z$ by $w,\bar w$ alone, since
$\alpha$ is not an integer. In particular $z=\sigma=0$ is invariant
in the formal normal form. Its equation is
\begin{equation}\label{d:ax}
     \dot w=w\big(i\Omega(|w|^2)-F(|w|^2)\big),\qquad
     \Omega(0)=\omega,\quad F(0)=0
\end{equation}
with real formal series. No invariance of this coordinate plane
for the actual finite truncation plus remainder is being assumed.

\begin{lemma}\label{d:finite}
For an analytic sink, $F$ in \eqref{d:ax} is not identically zero.
\end{lemma}
\begin{proof}
Use the original linear coordinates and the analytic local flow.
Near $(r,\eta,\tau,T)=(0,0,0,2\pi/\omega)$ consider the displacement
\[
   \Delta=\frac{\Phi_T(r,r\eta,r\tau)-(r,r\eta,r\tau)}{r},
         \qquad \eta\in\C,\quad \tau\in\R .
\]
It continues analytically over $r=0$ by division. The derivative
of $(\Ima\Delta_w,\Delta_z,\Delta_\sigma)$ in $(T,\eta,\tau)$ at
the base point is invertible, with blocks $\omega$,
$e^{2\pi i\alpha}-1$ and $e^{-2\pi\lambda/\omega}-1$. The analytic
implicit function theorem leaves one scalar real analytic residual
$\Rea\Delta_w(r)$.

If $F=0$ formally, the normal form has formal axial periodic motions
of period $2\pi/\Omega(\rho^2)$. Apply the inverse formal transformation
to an initial point $(\rho e^{i\psi},0,0)$. Make its first coordinate
real by solving for $\psi$ near zero after division by $\rho$, then
use its real part $r=\rho+O(\rho^2)$ as parameter. This gives a
formal solution to all displacement equations. To check a prescribed
Taylor order, perform the normalization a few degrees farther and
use the uniform finite-time flow estimate on a compact interval
containing $2\pi/\omega$. The error is of the order of the field
remainder before division by $r$. Formal uniqueness for the implicit
system gives zero Taylor series for the analytic residual. Its
vanishing would give nonzero periodic orbits arbitrarily close to
a sink, a contradiction.
\end{proof}

\subsubsection{Passing to the actual center dynamics}
Take any sufficiently differentiable local center manifold, for
example of class $C^4$ \cite{Carr}. In each finite normal chart it
is a graph $\sigma=\kappa(w,z)$ with zero value and differential at
the origin. The restricted center equations agree with the retained
resonant polynomial up to the needed high order. More precisely,
Taylor remainder estimates in the ambient space through two
derivatives lose at most the derivative order in powers of the
distance. Restriction to this graph preserves those estimates by
the chain rule and boundedness of its first two derivatives.
One need not differentiate a finite-regularity center graph to the
order of the normal form. Near zero trajectories starting sufficiently
close on the graph stay there for positive time by local invariance
and stability, and the restricted field is a sink.

Now use the chart of Section~\ref{d:real}. Each angular or $s$ derivative
of $(w,z)$ is $O(\rho)$ for bounded $u$, as are the $u$ derivatives.
The coordinate equations divide by at most one power of $\rho$.
This proves the remainder assertion of \eqref{d:form} with two
derivatives by normalizing sufficiently far. Resonant terms yield
coefficients independent of $\theta$ by equivariance. At $u=0$
the data are
\[
   U=0,\qquad B(\rho,0)=0,\qquad
   A(\rho,0)=F(\rho^2),\qquad Q(\rho,0)=\Omega(\rho^2).
\]
Lemma~\ref{d:finite} gives \eqref{d:inv}. The case of a smooth field
in Theorem~\ref{d:main} assumes this finite order directly. Along
$u=0$ the linear transverse equation commutes with $L$ by equivariance.
When $L\ne\pm I$ its matrix is scalar plus skew. When $\alpha=1/2$
we have $L=-I$, which permits the full real two-dimensional matrix.
This is exactly the antiperiodic case of Lemma~\ref{d:linear}. No
argument based on the sign of a Euclidean normal radius is required.

Proposition~\ref{d:realprop} produces a genuine $C^1$ invariant surface
tangent to the $w$-plane. Its normal quotient rotates at frequency
$\nu>0$. Theorem~\ref{d:rot} gives the central disk. Section~\ref{d:full}
below finishes the proof for the five-dimensional flow.

\begin{corollary}[No arithmetic exception]\label{d:arith}
For the spectrum of Theorem~\ref{d:main}, no assumption on a common
zero of the formal damping functions, their trace, the frequency
twist or the irrationality exponent is necessary for the smooth
type of the section. In particular the conclusion still holds for
an analytic sink if the formal two-action system in the irrational
case has a positive common zero branch with nilpotent Jacobian
and nonconstant formal frequency ratio.
\end{corollary}
\begin{proof}
The construction uses only a neighborhood of the $w$-axis to
obtain the surface, and the linear normal rotation along its germ
to determine the angle throughout a small neighborhood.
\end{proof}

\subsubsection{An independent shorter proof away from 1:2}\label{d:cone}
For $0<\alpha<1$, $\alpha\ne1/2$, the following verification of
Theorem~\ref{d:main} bypasses both Lemma~\ref{d:linear} and
Proposition~\ref{d:realprop}. It is useful in particular for the
irrational frequency problem.

Let $\rho=|w|$. On the formal fast axis write $\dot\rho/\rho=v(\rho)$
with $v(\rho)=c\rho^m+\cdots$, $c\ne0$, by Lemma~\ref{d:finite}
or the smooth finite-order assumption. The retained part of the
$z$ equation linear in $z,\bar z$ has only a complex scalar times
$z$. A term $w^k\bar w^l\bar z$ would require $k-l=2\alpha$.
Call the real part of this scalar $b(\rho)$. Choose an integer
$P>m+2$ so that $b-Pv$ has a nonzero leading term at order at most
$m$. At most one value is forbidden. Normalize through degree
$N>P+m+3$. For the actual restricted field $g=(g_w,g_z)$ use
the thin region
\[
          \mathcal C=\{|z|\le\rho^P,\quad 0<\rho<\rho_0\}.
\]
Inside it $\dot\rho/\rho=c\rho^m+o(\rho^m)$, and on its lateral
boundary
\[
      \frac{\dd}{\dd t}\log\frac{|z|}{\rho^P}
       =b(\rho)-Pv(\rho)
          +O\big(\rho^{P-1}+\rho^{N+1-P}\big).
\]
Here only the finite polynomials are evaluated. The $\rho^{P-1}$
bound follows from the variation of $g_w$ divided by $\rho$ and
the terms at least quadratic in $z,\bar z$ divided by $|z|$.
The lateral boundary thus has one strict crossing sign. If $c>0$
and that sign is negative, arbitrarily small interior points
escape forward to a fixed radius. If $c>0$ and the lateral sign
is positive, follow a fixed interior point backward. It stays
in the cone and tends to zero by the radial inequality, again
contradicting stability. Hence $c<0$.

Choose a smooth cutoff $\chi$ equal to one near zero and supported
in $[0,1/4)$ on the nonnegative axis. For $0\le t\le1$ let
\[
   g^{(t)}(w,z)=
     \left(g_w(w,z),\
          g_z(w,z)-t\,\chi(|z|^2/\rho^{2P})g_z(w,0)\right).
\]
Use zero correction at $\rho=0$. Since $g_z(w,0)=O(\rho^{N+1})$
with first derivative $O(\rho^N)$, and differentiating the cutoff
on its support costs at most $O(\rho^{-P})$, this is a continuous
path in $C^1$ with unchanged linear part. At $t=1$ the fast plane
is exactly invariant. The radial estimate throughout the cone and
the lateral crossing sign are unchanged.

All fields on the path have a common neighborhood in their basins.
Indeed choose initial points so small that original trajectories
stay in the coordinate neighborhood by stability. If the lateral
sign is inward, follow the original trajectory up to entry, then
use strict decay of $\rho$ inside the cone. If the sign is outward,
an exterior trajectory cannot enter. An interior one either remains
and tends to zero, or exits at a radius no larger than its initial
one and follows the original flow thereafter. Use stability of
the original field at the exit points. More explicitly take a
smaller radius of initial data for which the original flow from
points of twice that radius stays below $\rho_0/2$ in norm and
converges. This prevents access from the outer cap in either
argument. The same choice at arbitrary smaller target radii proves
stability for every parameter.

The smooth type of a small trapping domain is locally constant
on the path. At any parameter choose a smooth trapping domain
inside the common basin neighborhood, using the dimension-four
theorem of \cite{KS} and smoothing. The same boundary remains
strictly inward at nearby parameters by compactness, and comparison
by collars applies. Connectedness of the parameter interval gives
constant type. At $t=1$ use Theorem~\ref{d:rot}. Thus the original
domain is standard. This argument only needs an invariant disk for
the last field in the path. The earlier integral argument produces
one for the original field and includes $1:2$.

\section{Projective jets and the repeated Jordan block}\label{add:jets}
There are two distinct uses of a leading projective field. At
a semisimple repeated pair it gives a short sufficient test.
At a Jordan block a sequence of weighted charts forces that
test at a finite stage. Section~\ref{h:nf} will remove the
test altogether in the semisimple case.

\begin{theorem}[A sufficient test on the first projective drift]\label{d:equal}
Suppose that the two frequencies of Theorem~\ref{d:main} coincide instead, that the center
linear part is semisimple, and that $f$ is real analytic. Use the
circle-equivariant formal center normal form. Its first nontrivial
drift on radius and complex lines, with purely common phase terms
discarded, is denoted by $(A_0,B_0)$ as in Section~\ref{d:one}.
Here $B_0$ is a tangent field on $\CP^1$. The conclusions of
Theorem~\ref{d:main} hold if there is a line $\ell$ such that
\[
   B_0(\ell)=0,\qquad
   \big(A_0(\ell)\ne0\quad\text{or}\quad \det DB_0(\ell)\ne0\big),
\]
where the zero of $B_0$ is required in both alternatives.
In particular, for a fixed semisimple $1:1$ linear part, the $3$-jets of
fields for which the test on the cubic contribution fails at
every projective zero lie in a real algebraic subset of codimension
at least four. Here a vanishing projective and radial cubic pair
counts as failure of the cubic test.
\end{theorem}

\subsection{The first drift in the semisimple 1:1 resonance}\label{d:one}
Use the same finite normalization with $\nu=\omega$ and the chart
$\alpha=1$, $u=z/w$. The circle acts by common phase and real center
coordinates are the two complex variables and their conjugates.
All resonant center terms have odd degree. Globally, use the Euclidean
radius $R$ in $\C^2$ and the line $\ell=[w:z]\in\CP^1$. The formal
equations for $-\log R$ and $\ell$ project to series in $R^2$.
Call the pair of their coefficients at the first power $R^m$ where
at least one is not identically zero $(A_0,B_0)$. Thus $m\ge2$ is
even. Terms that merely change the common angular velocity do not
contribute. For clarity, if $G$ is the equivariant homogeneous center
term of degree $m+1$ and $e$ is a unit representative of a line,
the two coefficients are
\[
  -\Rea\langle e,G(e)\rangle,\qquad
  D\pi_e G(e),\qquad \pi:\C^2\setminus\{0\}\longrightarrow\CP^1 .
\]
This is independent of the phase of $e$. In a chart centered at
a chosen line we use instead $\rho=|w|$ and $s=-\log\rho$.
The change $R=\rho\sqrt{1+|u|^2}$ rescales the leading projective
field by a positive factor and adds a multiple of that field to
the radial equation, apart from the same rescaling. At a zero of
the projective field the two conditions of Theorem~\ref{d:equal}
are unchanged. Write the local leading terms as
\[
 A=\rho^m(a(u)+O(\rho)),\qquad B=\rho^m(b(u)+O(\rho)),\qquad b(0)=0.
\]

\begin{lemma}[Exclusion of a formal family of circles]\label{d:circle}
For an analytic sink there is no real formal Puiseux graph
$u=U(\rho)$ in a direction chart with $A(\rho,U)=B(\rho,U)=0$
identically. In particular a finite first drift exists.
\end{lemma}
\begin{proof}
Put $\rho=t^q$ to clear the exponents. The formal normal form
would give a formal family of closed orbits with initial point
$(t^q,t^q U(t^q),0)$ and period $2\pi/Q(t^q,U(t^q))$. The inverse
normalization gives formal solutions of the finite analytic
equations
\[
                 \Phi_T(p)-p=0
\]
for the original field near $(0,2\pi/\omega)$. As in
Lemma~\ref{d:finite}, the formal assertion can be checked at each
order on a bounded time interval. The real analytic approximation
theorem of Artin \cite{Artin}, applied in the one
independent variable $t$ with unknowns $p(t),T(t)-2\pi/\omega$,
gives convergent real solutions matching through order $q$.
They have $p(t)\ne0$ and $T(t)>0$ for small $t>0$. This violates
attraction. If all the drifts vanish, use the constant direction
$U=0$.
\end{proof}

\subsubsection{Two ways to find the required graph}
If $a(0)\ne0$, one may divide the formal $u$ equation by the
$s$ equation. The result is a regular equation in the form
\[
        U'=C U+O(|U|^2)+O(e^{-s}),\qquad C=Db(0)/a(0).
\]
Seek $U=\sum_{j\ge1}e^{-js}P_j(s)$ with real polynomial vectors.
The equation at step $j$ reads
\[
        P_j'-(jI+C)P_j=R_j(s)
\]
with polynomial right side determined by earlier terms. This always
has a polynomial solution. On the invertible primary block use the
finite series in differentiation for inversion, and on the nilpotent
block use an integrating factor which is a polynomial matrix with
polynomial inverse. No nonresonance among radial and projective
rates is required. The matrix in \eqref{d:reduced} tends to $C$.
The second case of Proposition~\ref{d:realprop} applies.

If $a(0)=0$ and $Db(0)$ is invertible, write $A=\rho^m\bar A$,
$B=\rho^m\bar B$ and solve directly
\[
       \bar B(\rho,U)=\bar A(\rho,U)(-\rho\,\partial_\rho U).
\]
The right side contains no coefficient of $U$ of the current
order, since $\bar A(0,0)=0$ and $U(0)=0$. The left side at that
order contains the invertible matrix $Db(0)$ acting on the new
coefficient. This gives a formal power series. If $A(\rho,U)$
vanished identically, so would $B(\rho,U)$, contrary to
Lemma~\ref{d:circle}. Thus there is finite radial order and the
first case of Proposition~\ref{d:realprop} applies. Both arguments
give a surface with rotating quotient, as required in
Theorem~\ref{d:rot}. In the first case an outward leading radial
sign would itself contradict stability.

\subsubsection{Counting cubic jets}
Use $(A_2,B_2)$ for the cubic contribution, allowing the identically
zero pair. If the cubic test fails at every zero, every zero of
$B_2$ must satisfy
\begin{equation}\label{d:inc}
    A_2=0,\qquad \det DB_2=0.
\end{equation}
This holds also when the first effective drift occurs later.
The tangent field $B_2$ on the two-sphere has a zero by the
hairy ball theorem.

First suppose that there are two distinct zeros. In the space of
equivariant cubics a fixed line imposes two real equations for
$B_2=0$, a third for $A_2=0$, and one more for the singularity
of $DB_2$. We check the independence needed for the dimension
estimate, also for the two lines together. A complex linear
basis change takes the two lines to the coordinate lines. It
preserves the incidence conditions by the change-of-radius argument
above, or directly since at a projective zero $G(e)$ is a complex
multiple of $e$. Write $G=(G_1,G_2)$ and evaluate at $(1,u)$.
Use the affine radius in this chart. The projective coefficient
is $G_2(1,u)-uG_1(1,u)$ and the radial one at zero is
$-\Rea G_1(1,0)$. Values and both real derivatives of $G$ can be
specified independently there and in the opposite chart. Indeed
the three monomials for value and first derivatives at the first
point are
\[
       w^2\bar w,\quad wz\bar w,\quad w^2\bar z
\]
and the three at the second point are
$z^2\bar z,wz\bar z,z^2\bar w$. They are distinct in each complex
output. Hence the real projective derivative is a free $2\times2$
matrix after the value conditions are imposed. Its singular set
has codimension one, including the rank-zero stratum in its closure.
The fixed pair imposes codimension eight, and the two lines vary
in dimension four. This gives codimension at least four.

If there is just one zero, it has index two by Poincar\'e--Hopf.
Its derivative must vanish. Indeed an isolated zero of a planar
field with rank-one derivative has index in $\{-1,0,1\}$. By using
one component as a coordinate, its local degree reduces up to sign
to the degree of the other component on the zero line of the first.
This follows by homotoping $(x,g(x,y))$ to $(x,g(0,y))$ on a small
rectangle without a boundary zero. Invertible derivatives give
index $\pm1$ as well. Thus the incidence at a fixed unique zero
imposes two projective values, one radial value and four derivative
entries. Subtracting the dimension two of the point gives codimension
at least five. A nonisolated zero set was covered by the two-point
case.

All incidences are semialgebraic in the affine charts, after clearing
positive denominators. Their projections have real algebraic closures
of the same dimension \cite{BCR}. With linear part fixed, the resonant
cubic after a fixed quadratic normalization is the freely chosen
resonant cubic plus a polynomial of the lower coefficients. This
is a surjective projection after a triangular polynomial change of
jet coordinates. The codimension bounds therefore hold in full
$3$-jet space. This proves the claimed bound in Theorem~\ref{d:equal}.
It is an ambient algebraic bound, with no density assertion relative
to the set of sinks.

\subsection{A nondiagonalizable repeated pair}\label{d:jordan}
\begin{theorem}[The Jordan case]\label{d:jord}
Let the center block of a real analytic five-dimensional sink with
one negative eigenvalue be a single complex Jordan block of size two
at $i\omega$, $\omega>0$, together with its conjugate. Then the
conclusions of Theorem~\ref{d:main} hold.
\end{theorem}
\begin{proof}
\emph{The form of the equations.}
Choose the linear center equations $\dot w=i\omega w+z$,
$\dot z=i\omega z$. Normalize with respect to the semisimple part.
On each nonzero weight space the homological operator is a nonzero
scalar plus a commuting nilpotent and is therefore invertible.
As before the stable variable is absent from the retained center
equations and the retained center terms are circle equivariant.
In these equations make the additional equivariant change whose
second coordinate is the first velocity minus $i\omega w$.
Its linear part is the identity. Thus, writing $z$ again for that
coordinate, the formal system has
\[
   \dot w=i\omega w+z,\qquad
   \dot z=i\omega z+w H(\rho,u),\qquad \rho=|w|,\quad u=z/w.
\]
Here $H$ is a series in even powers of $\rho$ starting in order
at least two with polynomial coefficients in $u,\bar u$. The
notation $wH$ is used only in the directional chart. All operations
can be truncated arbitrarily far, leaving the remainder estimates
of \eqref{d:form}. In particular
\begin{equation}\label{d:jfield}
 \dot s=-\Rea u,\qquad \dot u=H(\rho,u)-u^2,\qquad
 \dot\theta=\omega+\Ima u
\end{equation}
formally. Lemma~\ref{d:circle} applies verbatim to \eqref{d:jfield},
since its proof uses only the finite normalizations and the
original analytic periodicity equations.

\emph{Successive imaginary translations.}
Start with the zero real polynomial $h(\rho)$ and set
$u=i h(\rho)+y$. All polynomials $h$ used below vanish at zero.
We have $\dot s=-\Rea y$ and
\[
  \dot y=C(\rho)+M(\rho)y-y^2+O(\rho^2|y|^2),\qquad
  C=H(\rho,ih)+h^2 .
\]
Here $M$ is real linear, including the terms
$-2ih\,y-i\rho h'(\rho)\Rea y$ and the derivative of $H$.
The order of $M$ is positive or infinite. The constant $C$ cannot
vanish identically, since then $u=ih$ would give an excluded
formal family of circles. Set
\[
 k=\min\{\operatorname{ord}M,\tfrac12\operatorname{ord}C\}>0,\quad
 \beta=[\rho^{2k}]C,\quad M_0=[\rho^k]M .
\]
Take the order of a matrix to be the minimum over its entries,
and absent coefficients to be zero. At least one of $\beta,M_0$
is nonzero. Put $y=\rho^k v$. After dividing the two slow
equations by $\rho^k$ the leading pair becomes
\begin{equation}\label{d:weightpair}
          -\Rea v,\qquad
          G(v)=\beta+M_0v-v^2-k(\Rea v)v .
\end{equation}
Indeed differentiating $\rho^{-k}$ contributes $k\dot s\,v$ to
$\dot v$. Higher terms are power series in $\rho^{1/2}$.

\emph{The degree argument.}
The homogeneous part of $G$ is $-v(v+k\Rea v)$. On a unit
circle both factors have winding one, the second because
$(x,y)\mapsto((1+k)x,y)$ preserves orientation. Thus $G$ is
proper of degree two. If a zero of $G$ has nonzero real part,
the first construction of Section~\ref{d:one} applies to
\eqref{d:weightpair}, with powers of $\rho^{1/2}$ and with $j/2$
in place of $j$ in the polynomial recursion. If some imaginary
zero has invertible derivative, the second construction of that
section applies, again in $\rho^{1/2}$. In the second case the
radial rate on the resulting graph cannot vanish formally, by
Lemma~\ref{d:circle} upon substitution back into \eqref{d:jfield}.

For either construction use Proposition~\ref{d:realprop} in the
translated and scaled variable $v-v_0$, where $v_0$ is the chosen
zero. For the case with polynomial coefficients in $s$, take $q=2$ in its second case. The transverse matrix in
that case is bounded after dividing the two leading slow equations.
Only finitely many powers have been divided out, so the remainders
are still arbitrarily high in the new chart. For descent, the
actual ratio $u=ih+\rho^k(v_0+(v-v_0))$ and its first $s,\theta$
derivatives tend to zero by the bounds of that proposition.
The resulting surface is tangent to the eigenline $z=0$, with
rotating normal quotient even though the full center block is
not diagonalizable.

It remains to show that one of these two constructions occurs
after finitely many steps. Suppose all zeros are imaginary and
singular. On the imaginary axis,
\[
           G(ib)=\beta+bM_0(i)+b^2,\qquad b\in\R .
\]
There are at most two such points. If there are two, the imaginary
part of this polynomial vanishes identically, and its real part
has nonzero derivative at both roots. The derivative in the
imaginary direction is therefore real and nonzero there.
The imaginary component of the derivative in the real direction
is $\Ima M_0(1)-(2+k)b$. It cannot vanish at both roots. This
contradicts singularity at both.

The sole remaining zero $ib$ has local degree two and hence zero
derivative by the rank-one argument in Section~\ref{d:one}. If
$b=0$, the value and derivative would give $\beta=M_0=0$.
Thus $b\ne0$, and $M_0\ne0$ since the derivative in the
imaginary direction has to cancel $2b$. In particular $k$ is an
integer. Replace $h$ by $h+b\rho^k$. For the new system the
coefficient of $\rho^{2k}$ in $C$ is $G(ib)=0$. The coefficient
of $\rho^k$ in $M$ is
\[
    \delta v\longmapsto M_0\delta v-2ib\,\delta v
                              -ikb\Rea\delta v=DG(ib)\delta v=0.
\]
Terms from the higher nonlinear remainder are of strictly
larger order. Thus the next weight strictly increases.

If this exceptional step continued forever, the strictly increasing
integer weights would give a real formal series $h_\infty$ with
$H(\rho,ih_\infty)+h_\infty^2=0$ to every order. This again
contradicts Lemma~\ref{d:circle}. A finite step therefore gives the
invariant disk. Apply Theorem~\ref{d:rot} and the passage to the
full field below.
\end{proof}

\section{An existence theorem on even-dimensional spheres}\label{h:hardy}
The construction for equal frequencies will use the Hopf
projection $\Sphere^3\to\CP^1\simeq\Sphere^2$. We first give a
trajectory selection theorem in which the dimension can be any
positive even integer. Its independent variable will be a
logarithmic radius. The selection is made for a finite polynomial
system. Section~\ref{h:correct} supplies the passage to the original
field.

A Hardy field is an ordered differential field of germs at $+\infty$
of differentiable real functions, with derivative in the independent
variable $s$. Each nonzero germ has constant strict sign eventually.
Each germ has a limit in $\R\cup\{-\infty,+\infty\}$, by applying
this observation to its derivative. A bounded germ therefore has
finite limit, and its derivative tends to zero since that derivative
has a limit too. We use maximal Hardy fields, which contain $\R$
and the elementary logarithmico-exponential germs.

\begin{theorem}[A radial trajectory]\label{h:selection}
Let $M=\Sphere^{2l}\subset\R^{2l+1}$, $l\ge1$. Suppose $A(r,x)$ is
a real polynomial and $B(r,x)$ is polynomial with $x\cdot B(r,x)=0$
on $M$. Suppose that for some $c>0$, $m\in\mathbb N$, and all
sufficiently small $r>0$,
\begin{equation}\label{h:lower}
               |A(r,x)|+|B(r,x)|\ge c r^m
                         \qquad(x\in M).
\end{equation}
Then there is a curve $x(s)\in M$ for all sufficiently large $s$,
with coordinates in a common Hardy field, such that with $r=e^{-s}$
\begin{equation}\label{h:dir}
 A(r,x(s))x'(s)=B(r,x(s)),\qquad
 |A(r,x(s))|\ge (c/2)r^m .
\end{equation}
In particular $x(s)\to x_\infty$ and $x'(s)\to0$.
\end{theorem}

The system represented by \eqref{h:dir} is $\dot r=-rA$, $\dot x=B$.
The theorem by itself does not prescribe the time orientation.
The proof starts with finitely many inequalities at a single radius,
then passes to an ordered valued differential field and finally to
functions. A gap between logarithmic scales will be chosen only
after forming the field. This deals with quantities that tend to
zero more slowly than any power of $r$.

\subsection{The transfer used in the proof}
For an ordered differential field with a convex valuation ring
$\cO$ and maximal ideal $\m$, write $a\preccurlyeq b$ if
$a\in b\cO$ and $a\prec b$ if $b\ne0$ and $a/b\in\m$.
For the pre-$H$-field axioms we use the following sufficient
conditions (the second is the pre-d-valued condition)
\begin{equation}\label{h:pre}
 u>\cO\ \Longrightarrow\ u'>0,\qquad
 f\in\cO,\ 0\ne g\in\m\ \Longrightarrow\ f'\prec g'/g .
\end{equation}
Here $u>\cO$ means $u>b$ for every $b\in\cO$. We use
\emph{very small derivation}, meaning $\partial\cO\subseteq\m$.
The valuation need not be the one given by boundedness over
$\R$ at this stage.

\begin{lemma}[Transfer with a fixed radius]\label{h:transfer}
Suppose $K$ is a pre-$H$-field with very small derivation,
containing $\R$ as constants and with all nonzero real numbers
units of $\cO$. Suppose $0<r\in\m$, $r'=-r$. If a finite
system of algebraic differential equations and inequalities
over $\R(r)$ has a solution in $K$, it has a solution in a
maximal Hardy field with $r$ interpreted as $e^{-s}$ and with
all real coefficients unchanged.
\end{lemma}
\begin{proof}
Here are the precise external inputs. We use the language of ordered
valued differential fields with the relation $\preccurlyeq$.
By \cite[Lemma 13.12]{Max}, $K$ extends to an $H$-closed field
$K^*$ with small derivation, by an embedding preserving this
language. An $H$-closed field is an $\omega$-free newtonian
Liouville closed $H$-field. A maximal Hardy field $\HH$ is
$H$-closed by \cite[Theorem 11.19]{Max} and has small derivation,
as is also clear from the limit observation above. These two
fields have quantifier elimination in the expanded language
with total reciprocal and the $\Lambda\Omega$-cut predicates
\cite[Theorem 16.0.1]{ADH}. We spell out why the added structure
agrees on the parameters.

The two copies of $F=\R(r)$ are isomorphic as ordered valued
differential fields since $r$ is positive infinitesimal and
$r'=-r$ in both. The field $F$ is grounded. Indeed for any
$f\in F^\times$ of nonzero valuation, $f=r^j u$ with
$j\in\Z\setminus\{0\}$ and $u$ a unit regular and nonzero at
zero. Then $f'/f=-j+o(1)$ has valuation zero. Here the valuation on $F$ is the order at $r=0$,
since every rational function regular and nonzero there differs
from its real value by an element of $r\cO$. Thus the set of
valuations of such logarithmic derivatives has a largest member.
A grounded $H$-field has a unique $\Lambda\Omega$-cut
\cite[Section 16.3, in particular 16.3.19]{ADH}, as recalled at
the start of \cite[Section 12]{Max}. The expansions induced on
$F$ by $K^*$ and $\HH$ coincide, including total reciprocal.
Quantifier elimination now gives elementary equivalence over $F$,
as in the grounded-base argument of \cite[Lemma 13.14]{Max}.
The existential sentence holds in $K^*$ and therefore in $\HH$.
This step would not follow just from a parameter-free equivalence
of maximal Hardy fields.
\end{proof}

\subsection{Finite tests on a sphere}
For $r=e^{-s}$ set
\[
  L_1=s,\quad L_{j+1}=\log L_j,\qquad
  \eta_i=L_i'/L_i=(L_1\cdots L_i)^{-1}.
\]
Only a fixed finite number of logarithms is used. Put $n=2l+1$
and choose the $n+1$ indices
\[
                    I=\{1,4,7,\ldots,1+3n\}.
\]
Take $s$ sufficiently large for all the logarithms below. For
$v\in T_xM$ write
$\mathcal D_v g=-r\partial_r g+D_xg\,v$. The following three types
of tests will be used. The polynomials $P,Q$ have real coefficients,
$k\ge1$ is an integer and $i\in I$. A test with $g=P/Q$ is
activated only where $|Q|\ge r^k$.
\begin{align}
 |P|\le r^{k+1}
    &\quad\Longrightarrow\quad |\mathcal D_v P|<r^k ,
            &&\text{(polynomial test)}\label{h:test0}\\
 |g|\le L_{i+2}
    &\quad\Longrightarrow\quad
     |\mathcal D_v g|<\eta_i/\sqrt{L_{i+1}},
            &&\text{(upper test)}\label{h:test1}\\
 r^k\le |g|\le 1/L_i
    &\quad\Longrightarrow\quad
       -\mathcal D_v g/g>\eta_i/2 .
            &&\text{(lower test)}\label{h:test2}
\end{align}
At fixed $s,x$ the required inequalities in $v$ are strict and
convex. The polynomial test carries no restriction on a denominator.

\begin{lemma}\label{h:finite}
For any finite list of tests, for all sufficiently large $s$
there is a continuous tangent field $v$ on $M$ with $|v|<1$
satisfying every active test at every point of that sphere.
\end{lemma}
\begin{proof}
First prove pointwise feasibility simultaneously at all points.
The set of pairs $(s,x)$ at which the conditions are infeasible
is definable in $\R_{\exp}$, including the quantifier over tangent
vectors. If the projection is unbounded, o-minimality, definable
choice and one-variable regularity give a definable $C^1$ curve
$x(s)$ of infeasible points on a tail \cite{Wilkie,vdD}.
All finitely many activation conditions have constant truth values
on a further tail. For this curve take $v=x'(s)$. It is tangent
and tends to zero, since each component is bounded and its
derivative has a limit in the extended real line by definability.
Along the curve $\mathcal D_v$ is ordinary differentiation.

We check the strict bounds. The quotients of derivatives used
below are definable and so have extended limits.
\begin{enumerate}
\item If $|P|\le e^{-(k+1)s}$ then $P/e^{-ks}\to0$.
Consequently $P'/(-k e^{-ks})\to0$, by l'H\^opital's rule
applied using the existence of the derivative ratio limit.
Equivalently integrate the derivative comparison to infinity.
\item If $|g|\le L_{i+2}=\log L_{i+1}$, then
$g/\sqrt{L_{i+1}}\to0$. The ratio of their derivatives also
tends to zero, since any nonzero or infinite limit contradicts
the function ratio by integration. Now
$(\sqrt{L_{i+1}})'=\eta_i/(2\sqrt{L_{i+1}})$.
\item If $r^k\le |g|\le1/L_i$, then
$-\log |g|\ge\log L_i\to+\infty$. The limit of
$(-g'/g)/\eta_i$ is at least one, since a smaller limit would
contradict this inequality after integration.
\end{enumerate}
All active tests therefore hold on a common tail, a contradiction.

For fixed $s$ each activation set is closed on $M$, including
the cutoff on $|Q|$. Near a point extend its feasible vector
as a tangent field by orthogonal projection. The tests active
at that point remain satisfied where active by strictness.
All other tests stay inactive in a smaller neighborhood. A
partition of unity combines the local choices by convexity.
\end{proof}

\subsection{An elementary gap between logarithmic scales}
\begin{proof}[Proof of Theorem~\ref{h:selection}]
For any finite list and all sufficiently large $s$, use
Lemma~\ref{h:finite}. Since $\chi(\Sphere^{2l})=2$, the continuous
tangent field $B-A v$ has a zero. There $A\ne0$ by \eqref{h:lower} and
\begin{equation}\label{h:alg}
          v=B/A,\qquad |v|<1,\qquad |A|\ge(c/2)r^m .
\end{equation}
One cannot infer a differentiable family of such zeros.
The rest of the proof replaces this inference.

\emph{One ordered field.}
Index choices of $(s,x,v)$ by a finite list of tests and a
positive integer lower bound on $s$. Take an ultrafilter
containing the sets on which the list includes any prescribed
finite list and the lower bound exceeds any prescribed integer.
These sets have the finite intersection property. In the resulting
ultrapower $^*\R$ the elements $s,r,x,v,L_j,\eta_i$ satisfy
\eqref{h:alg} and every individual test, with $s$ infinite.
In particular no cutoff is taken to depend on the final ultrafilter.

Use the convex subring and its maximal ideal
\[
 \begin{aligned}
 \M&=\{a: |a|\le r^{-j}\text{ for some integer }j\ge1\},\\
 \mathfrak f&=\{a: |a|<r^j\text{ for every integer }j\ge1\}.
 \end{aligned}
\]
Indeed every element of $\M\setminus\mathfrak f$ has its inverse
in $\M$. Put $E=\M/\mathfrak f$, with its induced order, and
denote images by the same symbols. The powers $r^j$ survive, and
so do all of our logarithmic scales and their reciprocals. All
strict comparisons by a factor tending to infinity between these
scales persist. Let $K=\R(r,x_1,\ldots,x_n)\subset E$.
By \eqref{h:alg}, $v$ belongs to $K^n$. Give $K$ the derivation
\[
                     r'=-r,\qquad x'=v,\qquad a'=0\quad(a\in\R).
\]
This is well-defined. Whenever a polynomial in $r,x$ represents
zero, its value before reduction belongs to $\mathfrak f$, and
\eqref{h:test0} for all $k$ puts its prescribed derivative in
$\mathfrak f$. Thus the derivation into $K$ descends through the
ideal of relations, and extends by the quotient rule.
Any nonzero denominator in $K$ has absolute value at least $r^k$
before reduction for some $k$. The same observation applies to
a nonzero quotient, so that arbitrarily small denominator and
lower value cutoffs in the tests suffice.

\emph{Choose a valuation.}
There is an $i\in I$ for which $K$ has no positive element in the
closed interval
\begin{equation}\label{h:gap}
                        [L_{i+2},L_i]\subset E .
\end{equation}
Otherwise choose one $a_i$ in each interval. For $i<j$ in $I$
the quantity $a_i$ dominates every fixed positive integral power
of $a_j$ by an infinite factor. All $a_i$ are infinite. Thus
$r^{-1}$ and these $n+1$ elements are algebraically independent
over $\R$. Indeed, order the variables by decreasing size. In any
nonzero polynomial the lexicographically largest monomial dominates
the finite sum of all the others, using also that $r^{-1}$ dominates
every power of $L_1$. This contradicts
$\operatorname{trdeg}_{\R} K\le n+1$.

Fix such an $i$ and use the convex valuation ring
\[
  \cO=\{f\in K: |f|\le L_{i+2}^j\text{ for some integer }j\ge1\}.
\]
Its maximal ideal is $\m=\{f\in K: |f|<L_{i+2}^{-j}$
for every positive integer $j\}$. By \eqref{h:gap} and
$L_{i+2}^j<L_i$ we have
\[
   f\in\cO\ \Longrightarrow\ |f|<L_{i+2},\qquad
   0\ne g\in\m\ \Longrightarrow\ |g|<1/L_i .
\]
For the second implication apply the gap to $1/|g|$.
The inequalities are strict in $E$, so they hold before reduction
for the representatives of any given $f,g$. Apply
\eqref{h:test1}--\eqref{h:test2} with a sufficiently large $k$.
After reduction we get
\begin{equation}\label{h:valued}
   |f'|\le\eta_i/\sqrt{L_{i+1}},\qquad
                    -g'/g\ge\eta_i/2>0 .
\end{equation}
The bound $\eta_i/\sqrt{L_{i+1}}$ is smaller than every
$L_{i+2}^{-j}$, so $\partial\cO\subseteq\m$. Likewise
$|f'/(g'/g)|\le 2/\sqrt{L_{i+1}}< L_{i+2}^{-j}$ for each
fixed $j\ge1$, so $f'/(g'/g)\in\m$. For $u>\cO$ apply the second inequality to $1/u$
to obtain $u'>0$. This verifies both parts of \eqref{h:pre}.
The real constants are units when nonzero, and $0<r\in\m$.

\emph{Transfer.}
The finite system
\[
       x\cdot x=1,\quad A(r,x)x'=B(r,x),\quad
                    4 A(r,x)^2\ge c^2 r^{2m}
\]
holds in $K$. By Lemma~\ref{h:transfer} it holds in a maximal
Hardy field with $r=e^{-s}$. These finitely many germ identities
hold on a common tail. The transferred tuple itself is a solution.
The sampled points require no interpolation.
The limit assertions follow from boundedness of the coordinates. This proves Theorem~\ref{h:selection}.
\end{proof}

\subsection{A consequence for polynomial equations in odd dimension}
\begin{corollary}\label{h:odd}
A polynomial vector field $F$ on $\R^{2l+1}$ with an isolated
real equilibrium at zero, $l\ge 1$, has a nonconstant orbit tending to zero
in one time direction, with strictly monotone radius on a tail
and a limiting unit direction. Parameterized by $s=-\log |p|$,
its coordinates belong to a common Hardy field. In particular
membership of that tail in any fixed semialgebraic set is eventually
constant.
\end{corollary}
\begin{proof}
Put $p=rx$, $|x|=1$, and take
\[
  A=-x\cdot F(rx)/r,\qquad
  B=(I-xx^{\mathsf T})F(rx)/r .
\]
These are polynomial since $F(0)=0$. Isolation and the
\L ojasiewicz inequality \cite[Theorem 6.4]{BMSubanalytic} give
\eqref{h:lower} by $F(rx)/r=B-Ax$. Use Theorem~\ref{h:selection}.
The function $A$ along the curve is eventually of constant
nonzero sign. Use $\dd t/\dd s=1/A$ to recover the original time.
The time interval is infinite in the appropriate direction because
$A$ is bounded. The last assertion follows by taking the signs of
finitely many polynomial expressions in Hardy germs.
\end{proof}
For comparison, Brunella \cite{Bru} proved existence of an orbit
approaching an isolated analytic zero in dimension three, also in
a setting of invariant three-dimensional varieties. The corollary
uses polynomial data in arbitrary odd dimension. The Hardy
property here concerns a specific parametrization, and does not
assert definability of the full flow.

\section{The full semisimple resonance and the spectral conclusion}\label{h:nf}
The next theorem includes the case where every zero in the
criterion of Theorem~\ref{d:equal} is singular and has vanishing
radial rate.

\begin{theorem}[Semisimple resonance]\label{h:main}
Let $f$ be a real analytic vector field germ at a sink $0\in\R^5$.
Suppose that, in real linear coordinates $(Z,\sigma)\in\C^2\times\R$,
\[
                 Df(0)(Z,\sigma)=(i\omega Z,-\lambda\sigma),
                        \qquad \omega,\lambda>0.
\]
Then the following assertions hold.
\begin{enumerate}
\item On a local $C^4$ center manifold there is a locally invariant
$C^1$ surface through zero tangent to a complex line. Its small
closed subdisks can be chosen forward invariant.
\item In center coordinates every sufficiently small smooth trapping
domain is diffeomorphic to $\Disk^4$. Every sufficiently small smooth
trapping boundary of the full flow is diffeomorphic to $\Sphere^4$.
\item There is a time-preserving conjugacy of the flow on the
interior of a trapping domain to $\dot X=-X$ on $B^5$, a homeomorphism
at zero and a smooth diffeomorphism off zero.
\end{enumerate}
The same holds for a $C^\infty$ sink under the return estimate
\eqref{h:return} below.
\end{theorem}

The first-drift test in Theorem~\ref{d:equal} uses a zero of the projective field at
which the radial rate is nonzero or the projective derivative is
invertible. Neither condition is imposed here. The proof uses
a finite polynomial approximation only to find one direction curve.
The final surface is invariant for the actual field. No analytic
center manifold or convergent infinite normalization is required.

The two main issues in the proof are distinct. The choice of a
direction \emph{depending on the radius} requires a differential
equation. Choosing a zero of the angular velocity at each radius
would discard its derivative. The second issue is the order of
normalization. A weight chosen without a bound after the truncation
could cost more powers than are available. Sections~\ref{h:estimate}
and~\ref{h:correct} keep these choices in a fixed order.

\subsection{A uniform bound from one near-period}\label{add:period}
Write $\Phi_t$ for the flow in the original coordinates and
$T_0=2\pi/\omega$. The return estimate used for smooth sinks is
\begin{equation}\label{h:return}
 |\Phi_T(p)-p|\ \ge c_0 |p|^L\quad
 (0<|p|<r_0,\ |T-T_0|\le\delta),\qquad 0<\delta<T_0,
\end{equation}
for some integer $L\ge2$ and $c_0,r_0>0$. At an analytic sink
it is automatic. The flow is real analytic in a neighborhood of
$\{0\}\times[T_0-\delta,T_0+\delta]$. There are neither other
equilibria nor nontrivial periodic points in a sufficiently small
neighborhood within the basin. On a smaller compact cylinder
the common zero set of the displacement components is therefore
exactly $p=0$. Apply the real analytic \L ojasiewicz inequality
\cite[Theorem 6.4]{BMSubanalytic} to the squared norm of the displacement
and $|p|^2$, increasing the exponent to an integer if necessary.
This estimate uses the original five-dimensional flow. Its
exponent is fixed before any normal form is chosen.

\begin{lemma}\label{h:quotient}
For any sufficiently large integer $N>L+1$ one can take finite
coordinates in which the restriction to a $C^4$ center graph has
the form
\begin{equation}\label{h:nfz}
                \dot Z=i\omega Z+G_N(Z)+R_N(Z).
\end{equation}
Here $G_N$ is a circle-equivariant real polynomial of orders $3$
through $N$, and $|D^jR_N|\le C_N |Z|^{N+1-j}$ for $0\le j\le2$.
For the polynomial part put $r=|Z|$, $s=-\log r$, and use
$x\in\Sphere^2$ for the complex line of $Z$. The slow equations are
\begin{equation}\label{h:quot}
                   \dot s=A_N(r,x),\qquad \dot x=B_N(r,x)
\end{equation}
with polynomial coefficients on the sphere and
\begin{equation}\label{h:unif}
          |A_N|+|B_N|\ge c_N r^L\qquad(0<r<r_N,\ x\in\Sphere^2).
\end{equation}
The exponent $L$ in \eqref{h:unif} is independent of $N$.
\end{lemma}

\begin{proof}
Perform finite Poincar\'e--Dulac normalization in the full space
by near-identity polynomial changes. On each degree remove each
nonresonant monomial by division by its nonzero linear divisor.
The real parts of the resonance equations force stable degree zero
in retained center terms and stable degree one in retained stable
terms. Each homogeneous center term of degree $2j+1$ has bidegree
$(j+1,j)$ in $(Z,\overline Z)$, hence common phase equivariance.
The ambient remainder has the stated Taylor bounds. Restriction
to a $C^4$ center graph tangent to $\sigma=0$ preserves them by the
chain rule, using only two bounded derivatives of that graph.
Such manifolds exist by finite-regularity center manifold theory
\cite{Carr}. One can transport a prescribed local graph through
the finite chart and restrict the neighborhood so it remains
a graph. The restricted dynamics is a sink by stability and local
invariance.

Use the Hermitian inner product linear in its second entry. With
$e=Z/r$ put $P=e e^*$, a rank-one Hermitian orthogonal projection,
and write
\[
 g=G_N(re)/r,\quad A_N=-\Rea\langle e,g\rangle,\quad
 Q_N=\omega+\Ima\langle e,g\rangle,\quad b=(I-P)g.
\]
Then the velocity of the unit direction is $iQ_N e+b$ and
$\dot P=be^*+eb^*$. Identify $P$ with $x$ by
\[
       P=\tfrac12\begin{pmatrix}1+x_3&x_1-i x_2\\
                            x_1+i x_2&1-x_3\end{pmatrix}.
\]
Thus $|B_N|=2|b|$. The entries for $A_N,\dot P$ are phase-invariant
polynomials in $e,\bar e,r$. Pairing each factor of $e$ with a
conjugate factor expresses them as polynomials in the entries of
$P$ and $r$. This proves \eqref{h:quot} with $B_N$ tangent.

To prove the bound, take the actual initial point $(re,0)$ in
the finite \emph{ambient} coordinates. Compare its orbit on a
bounded time interval with
\[
               p_*(t)=(r e^{i Q_N t}e,0),
                     \qquad T_*=\frac{2\pi}{Q_N}.
\]
The scalar $Q_N$ is evaluated at the initial direction and radius
and held fixed. Since $Q_N=\omega+O(r^2)$, the time $T_*$ lies
in the interval of \eqref{h:return}. By equivariance, $p_*$ solves
the ambient equation with an error bounded by
$C_N r(|A_N|+|B_N|)+C_N r^{N+1}$ throughout $[0,T_*]$.
This also uses the stable factor in the retained stable equation.
The initial point need not lie on a center graph. Gronwall's
inequality and $p_*(T_*)=p_*(0)$ give this same upper bound, up
to a constant, for the actual displacement in the finite chart.
The local coordinate change and its inverse are Lipschitz on
a small neighborhood, so \eqref{h:return} gives a lower bound
$c'_N r^L$. Absorbing the remainder gives even a bound of order
$r^{L-1}$ for $|A_N|+|B_N|$. We retain the weaker \eqref{h:unif}.
\end{proof}

Apply Theorem~\ref{h:selection} to \eqref{h:quot} for any such $N$.
In a stereographic coordinate $u$ on the direction sphere centered
at the limiting line, write $U(s)$ for the resulting curve. Choose
a unitary basis so that
\begin{equation}\label{h:chart}
  Z=r e^{i\theta}\frac{(1,u)}{\sqrt{1+|u|^2}},\qquad u\in\C\simeq\R^2.
\end{equation}
Stereographic projection uses rational expressions in $x$.
Hence $U$ is a Hardy germ and $U,U'\to0$. Use $A,B,Q$ henceforth
for the finite polynomial part written as velocities of $s,u,\theta$
in this chart. In particular $Q$ is the speed of the phase of
the first component and need not equal $Q_N$ used for the test
circle above. The coefficients are rational in $(r,\Rea u,\Ima u)$
on the chart by the bidegree calculation, or by dividing the first
component by $Z_1$ and differentiating $u=Z_2/Z_1$. We have
\begin{equation}\label{h:ref}
       U'(s)=B(e^{-s},U(s))/A(e^{-s},U(s)),\qquad
                         |A(e^{-s},U(s))|\ge c'_N e^{-Ls}.
\end{equation}
All coefficients and their fixed finite $u$ derivatives along this
curve belong to a common Hardy field. Constants, the limiting line
and the curve itself may depend on $N$.

\subsection{A uniform two-dimensional estimate}\label{h:estimate}
For a continuous $y(s,\xi)$ with values in $\R^j$, periodic in
$\xi$ with period $2\pi$ and continuously differentiable in $\xi$,
put
\[
  \|y\|_{p,S}=\sup_{s\ge S} e^{ps}
  \left(\sup_\xi |y(s,\xi)|+\sup_\xi|\partial_\xi y(s,\xi)|\right).
\]
We use the Banach space of continuous maps of $s$ into periodic
$C^1$ functions with this norm. All matrix norms are Euclidean.

\begin{lemma}\label{h:matrix}
Let $M(s)$ be a real $2\times2$ matrix with entries in a common
maximal Hardy field and $\|M\|=O(e^{ds})$ for $d\ge1$. Put
\[
                  h=2d+2,\qquad G=16(d+2).
\]
There is a differentiable real invertible frame $H$ with
$\|H\|+\|H^{-1}\|=O(e^{hs})$ and the following property.
For any $p_0>0$ one may take $p\in[p_0,p_0+10G]$ so that
\[
   \mathcal L y=y'-(H^{-1}MH-H^{-1}H')y
\]
has a bounded right inverse in the norm $\|\cdot\|_{p,S}$ on
all sufficiently late tails. Its bound is independent of increasing
$S$. Primes here mean differentiation at fixed $\xi$.
\end{lemma}

\begin{proof}
We first record two facts for a Hardy germ $a=O(e^{ds})$.
Then $a'=O(e^{ds})$ because the bounded germ $e^{-ds}a$ has
derivative tending to zero. If $|a|$ is also bounded below by
a positive constant, $a'/a$ has a limit in $[0,d]$. Indeed it has
an extended limit, and integration of $(\log|a|)'$ rules out
either strict violation of that interval.

We reduce the matrix in the new frame to $D+E$, where
$\|E\|\le d+2$ eventually. The main part $D$ is real diagonal
or has the form $\mu I+\nu J$ for the standard skew rotation
$J$, with scalar rates having extended limits. If
$M-(\tr M)I/2\to0$, take $H=I$ and $D=(\tr M)I/2$.
Otherwise, in a fixed orthogonal basis the entry $b=M_{12}$
is bounded away from zero eventually. To see this, one can
use either original off-diagonal entry or, if both tend to
zero, rotate the axes by $\pi/4$ to detect the diagonal difference.
The entries have extended limits, including after this rotation.

Write $M=\left(\begin{smallmatrix}a&b\\ c&e\end{smallmatrix}\right)$.
For the homogeneous system $Y'=MY$ let $X=Y_1$. Then
\[
 X''=h_1 X'+h_0 X,\qquad
 h_1=a+e+b'/b,\qquad h_0=a'+bc-a(e+b'/b).
\]
Change coordinates to $X,V=(a-h_1/2)Y_1+bY_2$. Their matrix is
\[
       \begin{pmatrix} h_1/2&1\\ \Delta&h_1/2\end{pmatrix},
               \qquad \Delta=h_0+h_1^2/4-h_1'/2 .
\]
This change and its inverse are $O(e^{ds})$. Also $h_1=O(e^{ds})$
and $\Delta=O(e^{2ds})$. If $\Delta\to0$, take $D=(h_1/2)I$
and put the off-diagonal entries in $E$. Otherwise $\Delta$ has a
fixed nonzero sign on a tail and $a_0=\sqrt{|\Delta|}$ is bounded
below and $O(e^{ds})$. This is a Hardy germ since maximal Hardy
fields are real closed. Put $V=a_0 W$. Apart from the diagonal
correction $-a_0'/a_0$ in the second row, the off-diagonal matrix
is $a_0$ times a fixed symmetric or skew matrix. Diagonalize the
symmetric case by a constant orthogonal matrix. The correction has
norm at most $d+1$ on a tail by the two facts above. The full
frame and inverse have the asserted bound. All these are changes
of first-order systems, and no derivative of a forcing term occurs.

There are at most two real rates, the diagonal entries or the
single scalar $\mu$. For each finite limit $\lambda$ omit
$|p+\lambda|\le2G$ from the interval of length $10G$. At most
$8G$ in length is omitted. For a remaining $p$, all real rates
shifted by $p$ have absolute value at least $G$ on a tail, with
constant signs. Conjugate the equation by multiplication by
$e^{ps}$. For $D+pI$ integrate a negative block from $S$ to $s$
with initial value zero and a positive block from infinity to $s$.
In the direction of integration the propagator has norm at most
$e^{-G|s-t|}$, including the skew block where the additional
factor is an orthogonal rotation. The resulting inverse on the
unweighted space has norm at most $2/G$. It acts unchanged on
$\partial_\xi y$. Multiplication by $E$ is absorbed by a Neumann
series since $2(d+2)/G<1$. Undoing the weight proves the assertion.
\end{proof}

\subsection{Correcting the direction curve for the true field}\label{h:correct}
\begin{proposition}\label{h:lift}
The restricted center dynamics in Theorem~\ref{h:main} admits a
locally invariant $C^1$ surface tangent at zero to a complex line.
\end{proposition}
\begin{proof}
\emph{Order of the choices.}
Fix $L$ from \eqref{h:return}. For definiteness take
\begin{align*}
 d&=4(L+1),& h&=2d+2,& G&=16(d+2),\\
 p_0&=10(d+h+L+2),& p_1&=p_0+10G,& K&=p_1+h+5 .
\end{align*}
Take an integer $N>K+5(L+1)$ and use Lemma~\ref{h:quotient}
and the direction curve \eqref{h:ref} for this $N$. The order $N$
will not be increased. We may always increase $S$, the starting
value of $s$.

\emph{The divided equations.}
In \eqref{h:chart} the true velocities of $s,u,\theta$ have the
form $(A,B,Q)+(R_1,R_2,R_3)$. Each remainder is $O(e^{-Ns})$
through two derivatives in $(u,\theta)$ on a small fixed $u$-disk,
since switching coordinates costs at most one power of $r^{-1}$
and each chart derivative of $Z$ is $O(r)$. Throughout
\[
             |u-U(s)|\le e^{-(L+2)s},\qquad s\ge S ,
\]
both $A$ and $A+R_1$ have the sign of $A(e^{-s},U(s))$ and
absolute value at least $c_*e^{-Ls}$, by boundedness of $D_uA$
and \eqref{h:ref}. Use $s$ as independent variable with either time
orientation. Write
\begin{equation}\label{h:div}
 u'=P(s,u)+r_2(s,u,\theta),\qquad
 \theta'=q(s,u)+r_3(s,u,\theta),\qquad P=B/A,\quad q=Q/A .
\end{equation}
For $0\le j\le3$, $|D_u^j P|+|D_u^j q|\le C e^{ds}$.
The remainders in \eqref{h:div} and their derivatives through order
two in $(u,\theta)$ are $O(e^{-Ks})$. Indeed the first difference
has numerator $A R_2-B R_1$ and denominator $A(A+R_1)$, and
likewise for the angular equation. Two derivatives of the reciprocal
product cost at most four powers of $e^{Ls}$ in total, including
the original factors. This proves the claimed bounds.

\emph{Parametrization by trajectories.}
The reference equation is $U'=P(s,U)$. Its matrix
$M=D_u P(s,U)$ is in the Hardy field and is $O(e^{ds})$.
Use Lemma~\ref{h:matrix} to choose a frame $H$ and $p\in[p_0,p_1]$.
Set $b=p-d-h-2>0$. Choose a real primitive
$\Theta'(s)=q(s,U(s))$. For each label $\xi$ modulo $2\pi$
seek a trajectory
\[
       u=U(s)+H(s)y(s,\xi),\qquad
       \theta=\xi+\Theta(s)+v(s,\xi)
\]
with periodic $y,v$. Its equations, with primes at fixed $\xi$,
are
\begin{align}
  \mathcal L y&=H^{-1}
   \big(P(s,U+Hy)-P(s,U)-MHy+r_2(s,U+Hy,\theta)\big),
                       \label{h:eqy}\\
  v'&=q(s,U+Hy)-q(s,U)+r_3(s,U+Hy,\theta).
                       \label{h:eqv}
\end{align}
Use the maximum of the two norms with weights $p$ for $y$ and
$b$ for $v$. Apply the right inverse of Lemma~\ref{h:matrix} to
\eqref{h:eqy} and integrate the right side of \eqref{h:eqv} from
infinity to $s$. This last operator has norm at most $1/b$ in
weight $b$.

On the unit ball $|Hy|+|\partial_\xi(Hy)|\le C e^{-(p-h)s}$
and $|\theta_\xi|\le 2$. All arguments lie in the tube. In the
two weighted norms the right sides before integration have bounds
\begin{align*}
 C\big(e^{-(p-d-3h)S}+e^{-(K-p-h)S}\big),\qquad
 C\big(e^{-2S}+e^{-(K-b)S}\big),
\end{align*}
respectively. The first term comes from a quadratic Taylor
remainder of size $C e^{ds}|Hy|^2$ before multiplication by
$H^{-1}$, with the corresponding product estimate for one
$\xi$ derivative. In the angular equation use
$b+d+h-p=-2$. The same bounds hold for differences multiplied
by the input distance, after increasing $C$. More explicitly
the quadratic remainder difference in $C^1_\xi$ is bounded by
\[
 C e^{ds}(\|Hy_1\|_{C^1_\xi}+\|Hy_2\|_{C^1_\xi})
                 \|H(y_1-y_2)\|_{C^1_\xi}.
\]
This follows from the second and third derivatives of $P$.
For the angular term use the first two derivatives of $q$,
and for each $r_j$ its two small derivatives. The translation by
$\Theta(s)$ costs no $\xi$ derivative. All displayed decay
exponents are positive by construction. Thus the map is a
contraction into the unit ball for $S$ sufficiently large. Its
fixed point is continuously differentiable in $s$ by the integral
equations and has the stipulated continuous derivative in $\xi$.

\emph{A disk in Cartesian coordinates.}
At fixed $s$ one has $\theta_\xi=1+v_\xi>0$. Thus the label can
be replaced by the true phase, giving $u=\widetilde u(s,\theta)$.
We have
\[
 \widetilde u\to0,\qquad
 \widetilde u_\theta=O(e^{-(p-h)s}),\qquad
 \left.\frac{\dd u}{\dd s}\right|_{\xi}
       =U'+O(e^{-(p-h-d)s})+O(e^{-Ks})=o(1).
\]
Replacing fixed $\xi$ by fixed $\theta$ subtracts the product of
$\widetilde u_\theta$ with the phase velocity in \eqref{h:div},
of order at most $C e^{ds}$. Hence $\widetilde u_s=o(1)$ as
well. As a function of $a=r e^{i\theta}$ the map
\[
   a\longmapsto
        a\frac{(1,\widetilde u(-\log r,\theta))}
                    {\sqrt{1+|\widetilde u(-\log r,\theta)|^2}}
\]
extends at zero with continuous derivative $a\mapsto(a,0)$
there. Indeed differentiating the unit vector costs at most a
constant times $r^{-1}(|\widetilde u_s|+|\widetilde u_\theta|)$,
which is multiplied by $r$. Projection to the first coordinate
is locally invertible, so this is a $C^1$ embedded disk. Its
punctured part is swept out by solutions of the original restricted
equations. The disk is therefore locally invariant.

The sign of $\dot s$ on the disk must be positive. If negative,
points on the disk arbitrarily close to zero would reach a fixed
small radius in positive time, since $|\dot s|$ has a positive
lower bound on every finite $s$ interval in this tail.
This contradicts Lyapunov stability. The closed disks cut out
by smaller radii are forward invariant. After reversing the finite
coordinate changes these are closed surface disks with boundary,
and the surface is a graph in local coordinates.
\end{proof}

\subsection{A degree-nine test of the degenerate case}
Write $Z=(w,z)$, $r^2=|w|^2+|z|^2$, $X=|w|^2$, $Y=|z|^2$ and
\[
 V=r^2+\Rea(\bar w z),\qquad
 D=XY\big(r^2-4\Ima(\bar w z)\big)+r^8 .
\]
Consider the real polynomial vector field in five real variables
\begin{equation}\label{h:example}
  \dot Z=(i-D)Z+(0,8i XY V z)
             +\tfrac1{10}r^8(\bar z,-\bar w),\qquad
  \dot\sigma=-\sigma .
\end{equation}
The leading effective center term has degree seven and is already
circle equivariant. Its projective motion is relative rotation with
coefficient $8XYV$ on the unit sphere. Its only two projective
zeros are the coordinate lines. At each zero the projective field
vanishes to order at least three in a local affine coordinate,
since the factor $XY$ vanishes quadratically and the infinitesimal
relative rotation vanishes linearly. The leading radial rate
vanishes there as well. Thus the first-drift test fails at every
projective zero. Neither axis is invariant for the actual field
because of the degree-nine term. A different invariant complex
line would have to be a zero of the leading projective field.
The radial derivative of $r^2$ has both signs on every small sphere,
as is seen by taking $z=iw$ or $z=-iw$ with $w\ne0$.

For an independent check of attraction, $\tfrac12r^2\le V\le
\tfrac32 r^2$ and $|\nabla V|\le3r$. Without the conjugate term
we have
\[
    \dot V=-2DV-8XYV\Ima(\bar w z)=-2(XYr^2+r^8)V .
\]
The remaining term changes the derivative by at most $3r^{10}/10$.
It follows that $V+\sigma^2$ is a strict Lyapunov function.
Thus this is a sink satisfying Theorem~\ref{h:main}. The explicit
quadratic certificate is used to test the hypotheses of the
example. The proof of the theorem makes no assumption that a
definable certificate is available.

\subsection{Passage to the full flow}\label{d:full}

\begin{proof}[Conclusion of Theorems~\ref{d:main},
\ref{d:equal}, \ref{d:jord} and~\ref{h:main}]
In the three constructions of Sections~\ref{add:freqs}
and~\ref{add:jets} the normal quotient to the invariant disk
in the center chart has frequency $\nu$ or $\omega$. In the
last case Proposition~\ref{h:lift} gives a tangent complex line,
so the quotient is multiplication by $i\omega$. Apply
Theorem~\ref{d:rot} in dimension four. We obtain a smooth
central trapping disk $\Omega\diff\Disk^4$. Its type is
independent of the choice of a sufficiently regular center
manifold by Corollary~\ref{cor:center}. The marked assertion uses
the particular disk in the chosen center chart.

For clarity, the full section is obtained as follows. In coordinates
flattening the center graph the equation of the transverse variable
is $\dot\sigma=\sigma(-\lambda+o(1))$. This follows by subtraction
at $\sigma=0$ and integration of the normal derivative. On
$\Omega\times[-\delta,\delta]$ the caps are strictly inward, and
compactness gives the same property on the side for small $\delta$.
For a defining function $a$ of $\Omega$ and $b=\sigma^2-\delta^2$
use the regularized maximum of Lemma~\ref{lem:round}.
The two nonnegative weights in its derivative sum to one.
When both contribute on the zero level, both $a$ and $b$ lie
in $[-3\varepsilon/2,0]$, so the derivative is strictly negative.
Lemmas~\ref{lem:smooth} and~\ref{lem:block} now give a smooth
trapping section of type $\Double\Omega\diff\Sphere^4$.
The time-of-flight formula in Lemma~\ref{lem:section} proves
$(\mathrm L)_f$. Theorem~\ref{thm:marked} identifies the
equatorial pair in the regularity of the specified center graph.
\end{proof}

\begin{proof}[Proof of Theorem~\ref{thm:nonsingular}]
All nonstable eigenvalues are purely imaginary, and none is
zero. Conjugate pairing therefore gives $s\in\{1,3,5\}$.
For $s=3,5$ use Theorem~\ref{thm:main}. For $s=1$ the unique
stable eigenvalue is real and simple, and the remaining real block
has two nonzero frequencies. Distinct frequencies give
Theorem~\ref{d:main}. For equal frequencies the complex Jordan
form consists either of two simple blocks or of a single block
of size two at $i\omega$, together with their conjugates.
These cases are precisely Theorems~\ref{h:main}
and~\ref{d:jord}. The constructions on a $C^4$ center graph
give the asserted invariant surface in each case.
\end{proof}

\begin{corollary}[Possible zero multiplicities]\label{add:zero}
Let $m_0$ be the algebraic multiplicity of the eigenvalue zero.
If an analytic sink on $\R^5$ has a nonstandard section, then
\[
  (s,m_0)\in\{(1,2),(1,4),(0,1),(0,3),(0,5)\}.
\]
The same restriction for $s=1$ holds if only the marked central
domain is assumed nonstandard.
\end{corollary}
\begin{proof}
Theorem~\ref{thm:main} forces $s\le1$ for a nonstandard section.
Theorem~\ref{thm:nonsingular} forces $m_0>0$ in both assertions.
The number $5-s-m_0$ is even by conjugate pairing. Listing the
positive possibilities gives exactly the displayed set.
\end{proof}

\begin{corollary}[A normalized strict Lyapunov function]\label{d:lyap}
For every smooth sink satisfying $(\mathrm L)_f$, in particular
under Theorem~\ref{thm:nonsingular}, there is a positive definite continuous function
$V$ on $U$, smooth on $U\setminus\{0\}$, with
\[
        L_f V=-2V\quad\text{off zero},\qquad
        V^{-1}(c)\cong\Sphere^4\quad(0<c<1).
\]
There is also a smooth strict Lyapunov germ, flat at the equilibrium,
with the same level foliation near zero.
\end{corollary}
\begin{proof}
Take $V=|h|^2$ for the conjugacy in the definition of $(\mathrm L)_f$. Differentiation along the flow gives the equation and the inverse image of a concentric sphere gives each level. For the smooth version use a smooth locally finite
nonnegative partition of unity $(\chi_j)_{j\ge1}$ on a small
interval $(0,c_0)$ subordinate to dyadic intervals about $2^{-j}$
with compact closures away from zero (restrict the construction
from a slightly larger interval). On sufficiently small levels
the closed bands of $V$ are compact in the punctured neighborhood.
Choose $0<d_j\le2^{-j}$ so small that every Cartesian derivative of
$(d_j\chi_j)(V)\,\partial_i V$ of order at most $j$ has norm
at most $2^{-j}$ for each $i$, and likewise for derivatives of
$d_j\chi_j$ through order $j$. For any finitely many top intervals
one may work on a smaller sublevel set. Then
\[
     g(t)=\sum_j d_j\chi_j(t)>0,\qquad
     W(p)=\int_0^{V(p)} g(t)\dd t
\]
give a continuous $W$ vanishing at zero. Its first partial
derivatives extend smoothly and flatly across zero by the uniformly
convergent derivative series, extending each individual summand
by zero. Integrating on radial segments shows these are the
derivatives of the extension of $W$. Thus $W$ is smooth and flat,
and $L_fW=-2Vg(V)<0$ off zero.
\end{proof}
This conclusion places no semialgebraic, subanalytic or other
definability condition on $V$ or $W$.

\subsection{An application to the forward images of a ball}

A conjugacy that is smooth off the sink need not preserve
subanalyticity. The next assertion concerns the Euclidean
balls in the original coordinates.

\begin{corollary}[Saturation for an invertible linearization]\label{add:saturation}
Let $f$ satisfy Theorem~\ref{thm:nonsingular}. For each sufficiently
small closed ball $B$ centered at zero, the positive saturation
$K=\bigcup_{t\ge0}\Phi_t(B)$ is globally subanalytic and admits a
definable triangulation by a collapsible polyhedron. If $s=1$,
the reduced coordinates of every chosen $C^r$ center graph,
$r\ge3$, contain arbitrarily small positively invariant
semialgebraic neighborhoods semialgebraically homeomorphic to $\Disk^4$.
\end{corollary}

\begin{proof}
First we produce a polynomially parametrized trapping disk
$D\subset\Int B$. A sufficiently small smooth trapping domain
has boundary diffeomorphic to $\Sphere^4$ by
Theorem~\ref{thm:nonsingular}. It is contractible by uniform
attraction. Capping it by a disk gives a simply connected homology
five-sphere by van Kampen and Mayer--Vietoris, hence a homotopy
sphere. The equality $\Theta_5=0$ and ambient isotopy of disk
embeddings \cite{KM,Pal} identify the original domain with a smooth
five-disk. Approximate a smooth parametrization of the closed disk
in $C^1$ by a polynomial map, using smooth extension and polynomial
approximation on a box. Embedding, strict inwardness and the position
of zero in the interior persist under sufficiently small perturbations.
The image and the inverse parametrization are semialgebraic.
The very same approximation in the four-dimensional graph coordinates,
starting with the central disk of Theorem~\ref{thm:nonsingular},
proves the second assertion. It requires no analytic regularity of
the graph.

Choose $T$ so large that $\Phi_t(B)\subset\Int D$ for $t\ge T$.
Then $K=\Phi_{[0,T]}(B)$ is compact and globally subanalytic by
analytic dependence on a neighborhood of the compact parameter set.
We describe its part outside $\Int D$ in the coordinates of the
section $M=\partial D$. Every point there reaches $M$ exactly once,
within time $T$. The hit and its time define a homeomorphism onto
a compact subset of $M\times[0,T]$, with inverse
$(p,u)\mapsto\Phi_{-u}(p)$. Its graph is globally subanalytic by
the same finite-time argument on the forward flow. Since $K$ is
forward invariant, each fiber is an interval $[0,b(p)]$, with
$b(p)$ bounded below by a common positive number since $M\subset\Int B$.
The point at time $-b(p)$ lies on $\partial B$. Otherwise its
representation as a forward image of a point of $B$ would allow a
further short backward continuation in $K$, using either positive
elapsed time or the interior of $B$.

Triangulate $M$ definably so that $b$ is continuous on each open
simplex \cite{vdD}. Over a point $p$ in its closure, the limiting
values along that simplex form a connected set, by taking nested
closures of the images of small convex neighborhoods in simplex
coordinates. All these values lie in $[0,b(p)]$ by compactness, and
are zeros of $|\Phi_{-u}(p)|^2-\operatorname{rad}(B)^2$. This
analytic function is negative at zero and has only finitely many
zeros on the compact interval. Thus each open simplex carries a
single continuous extension of its height to its closure, bounded
above there by the actual height.

For each closed simplex take the prism below this extended height.
Its height is positive, so normalization identifies the prism
definably with a product. In decreasing order of base dimension,
remove each prism relative to its bottom and lateral faces. Those
faces are exactly the intersection with the remaining set, since
the prisms on proper faces reach at least as high. In a compatible
triangulation this is a PL ball attached along a boundary ball by
the o-minimal Hauptvermutung for pairs \cite{ShiPL}. These
polyhedral collapses admit a simplicial realization after
subdivision \cite[Part~I, Section~4.3]{BuoCollapse}. What remains
is $D$, of standard PL type by its semialgebraic parametrization,
which collapses to a point.
\end{proof}

\section{Singular spectra and stability under perturbations}\label{d:extension}

\subsection{Restriction to an invariant hypersurface}
The topological argument also works when the normal angular speed
tends to zero. In Section~\ref{d:top} the only use of its uniform
positive lower bound after the angular coordinate is chosen is
to realize a bounded nonnegative shift. For a $C^1$ sink in
dimension four it suffices to have a $C^1$ chart with invariant
plane $\{\zeta=0\}$ in which
\begin{equation}\label{d:winding}
  \frac{\dd}{\dd t}\arg\zeta>0\quad(\zeta\ne0),\qquad
  \int_0^\infty \frac{\dd}{\dd t}\arg\zeta(\Phi_t(p))\dd t
       =+\infty
\end{equation}
for each sufficiently close $p$ off the plane. The individual
flight time then exists, is $C^1$ locally off the binding and
vanishes on a neighborhood of it. Compactness of the starting
section gives its boundedness. The rest of the proof is unchanged.

\begin{theorem}[Finite-time control transverse to a hypersurface]\label{d:slab}
Let a smooth five-dimensional sink have a smooth invariant
hypersurface $M=\{y=0\}$, where $\dd y(0)\ne0$. Suppose that for
some fixed $T>0$ the local flow satisfies
\begin{equation}\label{d:discrete}
             |y(\Phi_T(p))|\le |y(p)|
\end{equation}
throughout a neighborhood of zero. If the restriction to $M$ has
a standard four-dimensional trapping domain, then the full section
is standard and $(\mathrm L)_f$ holds. In particular one may use
Theorem~\ref{d:rot} or \eqref{d:winding} on $M$. For an analytic
restriction the four-dimensional arguments of
Theorems~\ref{d:main}, \ref{h:main} and~\ref{d:jord} also apply without
the extra stable coordinate.
\end{theorem}
\begin{proof}
In local coordinates the normal equation is $\dot y=y\,a(p)$ with
$a$ smooth by division. The function
\[
  Y(p)=\int_0^T y(\Phi_t(p))\dd t=
   y(p)\int_0^T\exp\left(\int_0^t a(\Phi_v(p))\dd v\right)\dd t
\]
is again a smooth transverse coordinate, with the same sign as $y$.
Sign preservation and \eqref{d:discrete} imply
$Y L_fY=Y(y\circ\Phi_T-y)\le0$.
In the coordinates using $Y$, choose a small standard trapping
domain $D$ in $M$ and form $D\times[-\delta,\delta]$. The side
face is strictly inward for small $\delta$ and the caps are weakly
inward. Use the same regularized maximum as in Section~\ref{d:full},
now with $b=Y^2-\delta^2$. The defining function $F$ of the rounded
boundary has $L_f F\le0$ throughout a small collar, since the side
inequality is strict in a neighborhood of the side and $L_f b\le0$
everywhere. Its differential is nonzero there after shrinking the
collar, by independence of the side and cap coordinates at the corner.

For a compact collar $C$ disjoint from zero in that neighborhood
choose $T_1$ with
$\max_C |\Phi_{T_1}(p)|^2<\tfrac12\min_C |p|^2$ by uniform
attraction. Then
\[
      W(p)=\int_0^{T_1}|\Phi_t(p)|^2\dd t,\qquad
      L_f W=|\Phi_{T_1}(p)|^2-|p|^2<0\quad(p\in C).
\]
The graph $F+\eps W=0$ in this collar is strictly inward for small
$\eps>0$ and has the same smooth type as $F=0$, by the implicit
function theorem on collar lines. Section~\ref{d:full} now applies.
For a four-dimensional analytic restriction in the stated spectral
classes the displacement arguments simply omit $\sigma,\tau$ and
the stable displacement equation, and the finite normalizations
are performed on the restriction itself.
\end{proof}

\begin{corollary}[A test by a single averaged polynomial]\label{d:average}
In the setting of Theorem~\ref{d:slab}, suppose the linear flow
$e^{tDf(0)}$ is periodic of period $T$ and the first nonzero
homogeneous term $a_j$ of $a$ satisfies
\[
           \int_0^T a_j(e^{tDf(0)}p)\dd t<0
               \qquad(p\ne0).
\]
Then \eqref{d:discrete} holds near zero.
\end{corollary}
\begin{proof}
On $[0,T]$ one has $\Phi_t(p)=e^{tDf(0)}p+O(|p|^2)$ uniformly.
The integral of $a$ differs from the displayed homogeneous
polynomial by $O(|p|^{j+1})$. Compactness on the unit sphere
and the exact multiplicative equation for $y$ give the claim.
\end{proof}

\paragraph{Zero linear part.}
If the field on $M$ equals $b(x)g(x)$ with $b>0$ off zero, and
$g$ is a four-dimensional sink as in Theorem~\ref{d:rot}, the same
central trapping boundaries work regardless of how fast $b$ vanishes.
The following family also shows the scope of \eqref{d:winding} without
requiring a common factor. In $(w,z,y)\in\C^2\times\R$, let
\[
 \begin{aligned}
 \dot w&=(-1+i)|w|^{2j}w+y^2 P(w,z,y),\\
 \dot z&=(-1+i)|z|^{2k}z+y^2 Q(w,z,y),\qquad
 \dot y=-y^{2l+1},
 \end{aligned}
\]
where $j,k,l\ge1$ and $P,Q$ are arbitrary smooth complex-valued
germs, in particular arbitrary analytic germs. The linear part
vanishes. On $y=0$ the $z$ angle has positive speed off its plane
and its accumulated increase is
$(2k)^{-1}\log(1+2kt|z(0)|^{2k})$. To check stability directly,
take any sufficiently small radius $R$ in the two complex variables.
On $|w|^2+|z|^2=R^2$ the radial derivative at $y=0$ is strictly
negative, hence remains so for $|y|\le\delta(R)$ small. Together
with the scalar equation these products prove stability. The
positive limit set lies in $y=0$, and its compact invariance
forces it to be the origin by strict radial decrease on that plane.
Thus the theorem applies. This example illustrates the zero-linear-part
extension. Its restriction has round trapping disks as well.

\subsection{Flat time-dependent errors}\label{t:sec:control}

\begin{theorem}\label{t:th:control}
Let a smooth five-dimensional sink have at least one nonzero imaginary
frequency in the spectrum of its linearization. There is a smooth
scalar function $\rho(x)>0$ off zero, flat at zero, with the following
property. If zero is Lyapunov stable uniformly for
\begin{equation}\label{t:eq:controlled}
             \dot x=f(x)+\rho(x)u(t),\qquad |u(t)|\le1,
\end{equation}
for piecewise constant controls, the trapping section is standard.
In particular stability under errors bounded by $c|x|^N$ for even
one finite $N$ and some $c>0$ suffices. If the section is nonstandard,
one can choose a single smooth time-dependent control of norm at most
one in \eqref{t:eq:controlled} for which stability from initial time
zero fails.
\end{theorem}

\begin{proof}
Write the linear part as a commuting sum of its real semisimple,
imaginary semisimple and nilpotent parts, in real coordinates.
Normalize formally by degree. On a homogeneous component with
nonzero semisimple homological eigenvalue the homological operator
is a nonzero scalar plus a commuting nilpotent, hence invertible.
The remaining monomials commute with the imaginary semisimple part,
since the real and imaginary parts of their resonance equation vanish
separately. Borel's smooth realization of jets applied to the formal
change gives an actual smooth local diffeomorphism $y=\Psi(x)$.
The Taylor series of $F=\Psi_* f$ is invariant under the compact torus
obtained by closing the imaginary linear flow, made orthogonal in a
fixed inner product. Take a nontrivial circle subgroup $G$.
For $F_g(y)=g^{-1}F(gy)$ the differences $F_g-F$ are uniformly flat
in $g$ by Taylor's formula and compactness.

Choose a positive smooth radial majorant $a(|y|)$ flat at zero for
$\max_g|F_g(y)-F(y)|$. To do so take a smooth dyadic partition on
annuli of radii $2^{-j}$ and average, with those weights, the
suprema on each corresponding closed annulus enlarged by a factor
two, plus $2^{-j^2}$. The partition derivatives of order $l$ are
$O(2^{jl})$ with bounded overlap. The coefficients decay faster than
any power of $2^{-j}$, proving flatness. Choose
$\rho(x)=C a(|\Psi(x)|)$ with $C$ greater than twice a local bound
on $\|D\Psi^{-1}\|$ in the chosen norms. In the new coordinates every
switched velocity
\[
                 F_g(y)+a(|y|)v,\qquad g\in G,\quad |v|\le1
\]
is permitted by \eqref{t:eq:controlled}. Here the controls in original
coordinates can depend continuously on time on each segment.
Uniform stability for piecewise constant controls suffices by
approximation on each finite interval, with a smaller target radius
and continuous dependence before first exit.

Start with a small closed round ball. The closure $K$ of its reachable
set under finite concatenations of these switched fields remains in
an arbitrarily small ball by the assumed stability. The set is
$G$-invariant by the equivariance of the family, and is positively
invariant under each individual field by concatenation and continuity.
It contains the starting ball. Let $d$ be the distance to $K$ and $p$
a nearest point to $y\notin K$. Comparing the squared distance with
the orbit from $p$ for the velocity $F+a v$ at time zero gives
\[
 \left\langle \frac{y-p}{|y-p|},F(p)\right\rangle\le-a(|p|).
\]
Since $\partial K$ is compact away from zero, at differentiability
points of $d$ in a sufficiently thin exterior band we have
$\nabla d\cdot F\le-c_0<0$ by local Lipschitz continuity of $F$.
Convolve $d$ with a radial smooth mollifier of radius much smaller
than the band width. The convolution is $G$-invariant. On a smaller
closed band separated from $K$ the same strict inequality persists
with half the margin, by $|\nabla d|\le1$ almost everywhere and
uniform continuity of $F$. Uniform approximation puts an intermediate
positive level entirely in this band. Its sublevel is compact, strictly
inward, contains zero in its interior and lies inside the basin.
It is connected since all its points converge to zero.

The boundary is a smooth homotopy four-sphere by the flow product
and the homotopy type of a punctured contractible five-domain
\cite{W67}. The circle action on it is nontrivial since the proper
linear fixed subspace cannot contain a surrounding hypersurface.
Factor out the finite kernel. The classification of closed simply
connected smooth four-manifolds with an effective circle action
\cite{Fint,Pao,Per} implies that it is standard, as its second
homology vanishes. This use of an action requires no exact symmetry
of $f$.

Finally if the section is nonstandard, uniform stability fails for the
constructed $\rho$. There is a fixed small escape radius and arbitrarily
small initial conditions with finite control segments reaching that
radius. Shrink the target by a factor two. Smooth controls compactly
supported in the interiors of the segments still give escape to the
smaller target by finite-time approximation. Concatenate such segments,
separated by one unit of zero control. For rigor, smoothly extend the
data with a cutoff outside a larger ball so all finite-time maps are
diffeomorphisms fixing zero. Once a finite prefix is fixed, choose the
next escaping initial state so small that its inverse image under the
prefix is within $1/j$ of zero at stage $j$. Its trajectory either
escaped earlier or escapes during this segment. The locally finite
concatenation is a single smooth control. Stopping at the first exit
removes any dependence on the extensions.
\end{proof}

\begin{corollary}\label{t:co:margin}
Under the frequency assumption of Theorem~\ref{t:th:control}, suppose
there are arbitrarily small smooth trapping domains $D$ such that
for one $c>0$ and finite $N$ independent of $D$,
\[
           -\langle\nu(x),f(x)\rangle\ge c |x|^N
                    \qquad (x\in\partial D)
\]
with $\nu$ the outward unit normal. Then the section is standard.
\end{corollary}
\begin{proof}
All sufficiently small members remain strictly inward for the flat
control radius in Theorem~\ref{t:th:control}, which gives uniform
stability for that controlled family.
\end{proof}

The control in Theorem~\ref{t:th:control} depends on time. The
conclusion does not assert instability under an autonomous flat
perturbation.

\section{Discussion and open problems}\label{sec:discussion}
\subsection{Which analytic spectra can still be exceptional?}
Theorem~\ref{thm:nonsingular} addresses a question about the
smooth type of a section for a field already known to be
asymptotically stable. It gives no spectral test for attraction
of a nonhyperbolic equilibrium. By Corollary~\ref{add:zero},
the remaining general problem for analytic sinks is confined
to the five multiplicity patterns listed there. None of those
patterns is asserted to support an exotic section.

For $s=1$, the unresolved cases have a zero pair and one rotating
pair, or four zero eigenvalues, with possible nilpotent blocks.
A rotating quotient is still sufficient by Theorem~\ref{d:rot}.
Its construction in the resonant case used a nonzero common
frequency to bound the return time. That bound is lost in the
zero eigenspace. For $s=0$ there is no contracting factor.
Theorem~\ref{d:slab} replaces it by finite-time transverse control
when an appropriate invariant hypersurface is available.
With a nonzero frequency,
Theorem~\ref{t:th:control} forces instability under suitable flat
controlled errors if the section is nonstandard. Stability
for the unperturbed field alone does not give the requisite
uniform estimate.

Theorem~\ref{h:main} treats all degeneracies at semisimple
resonance. The reduction on the sphere of lines uses its
nonzero Euler characteristic, and the correction uses the real
dimension two of the variational equation.

It remains to determine whether an analytic sink with a singular
linear part must have a standard section. In particular, if there
is one contracting direction and a zero pair, a single nonreal
pair remains. An invariant surface tangent to the generalized zero
eigenspace would permit the rotating normal argument. The spectral
splitting alone does not provide such a surface by the center
manifold theorem, since the nonreal pair is also central.

For smooth sinks the marked and unmarked problems have distinct
topological formulations. Cutting a marked section yields the
actual central domain. The ordinary flow only detects its double.
In particular, realizing a nonstandard homotopy four-sphere with
no stable eigenvalues does not settle the product question at $s=1$.

\section*{Declarations}

\noindent\textbf{Data availability.} This theoretical study did not generate or analyze datasets.

\end{document}